\documentclass{article}
\usepackage[a4paper, portrait, margin=3cm]{geometry}
\usepackage{amssymb}
\usepackage{amsmath}
\usepackage[english]{babel}
\usepackage{eurosym}
\usepackage{tabularx,booktabs}
\usepackage{graphicx}
\usepackage{enumitem}
\usepackage{biblatex}
\usepackage{csquotes}
\usepackage{amsthm}
\usepackage{xspace}
\usepackage{hyperref}
\usepackage{algorithm}
\usepackage{algpseudocodex}
\usepackage{multirow}   
\usepackage{placeins}   
\usepackage[commandnameprefix=ifneeded]{changes}    
\usepackage{subcaption} 
\usepackage{authblk}    
\usepackage{orcidlink}  
\usepackage{cleveref}

\newcommand{\R}{\mathbb{R}}
\newcommand{\C}{\mathbb{C}}

\newcommand{\N}{\mathbb{N}}

\renewcommand{\vec}[1]{\mathbf{#1}}
\newcommand{\mat}[1]{\mathbf{#1}}
\newcommand{\transpose}{^\mathsf{T}}

\newcommand{\norm}[1]{\left\|#1\right\|}

\newcommand{\pd}[3][]{\frac{\partial^{#1} #2}{\partial #3^{#1}}}
\newcommand{\pdx}[1][]{\pd[#1]{}{x}}
\newcommand{\pdy}[1][]{\pd[#1]{}{y}}

\renewcommand{\O}[1]{\mathcal{O}\left(#1\right)}

\newcommand{\dy}{\,d\vec{y}}

\newcommand{\etal}{et~al.~}

\newcommand{\phantomeq}{\phantom{=\;\;}}

\newtheorem  {remark}       {Remark}
\numberwithin{theorem}      {section}
\numberwithin{lemma}        {section}
\numberwithin{corollary}    {section}
\numberwithin{definition}   {section}
\numberwithin{remark}       {section}
\numberwithin{equation}     {section}
\AddToHook{env/subequations/after}{}

\newcounter{algorithmicenv}
\AddToHook{env/algorithmic/begin}{\stepcounter{algorithmicenv}}
\makeatletter
\renewcommand{\theHALG@line}{\arabic{algorithmicenv}.\arabic{ALG@line}}
\makeatother
\numberwithin{figure}       {section}
\numberwithin{table}        {section}

\DeclareMathOperator{\lft}{Lift}
\DeclareMathOperator{\prj}{Proj}
\DeclareMathOperator{\skp}{Skip}
\DeclareMathOperator{\unt}{UNet}
\DeclareMathOperator{\cnv}{Conv}
\DeclareMathOperator{\trcnv}{TrConv}
\DeclareMathOperator{\dense}{Dense}
\DeclareMathOperator{\pw}{PW}
\newcommand{\pwpre}{\pw^{(\text{pre})}}
\newcommand{\pwpost}{\pw^{(\text{post})}}
\let\Im\relax\DeclareMathOperator{\Im}{Im}

\title{Two-level preconditioning with Matrix-free NGOs}
\author{Hugo Melchers and Michael Abdelmalik and Barry Koren}
\date{November 2026}

\bibliography{references/deep-learning}
\bibliography{references/additional-references}
\bibliography{references/deep-preconditioning}
\bibliography{references/greens-functions}
\bibliography{references/misc}
\bibliography{references/neural-operators}
\bibliography{references/preconditioning}

\definechangesauthor[name=Hugo, color=blue]{hugo}

\newif\ifthesis
\thesisfalse

\begin{document}

\maketitle
\begin{abstract}
    This work considers the use of neural operators as preconditioners for discretised linear partial differential equations. We present a neural operator architecture that is based on the Neural Green's Operator (NGO, \cite{melchers2026neural}), but is computationally more efficient. The operator architecture can be restricted to be symmetric, positive-definite, or both, allowing for effective use in preconditioned Krylov methods that place such requirements on the preconditioner. The neural operators are trained using a training strategy based on the method of manufactured solutions, which does not require solving any PDE as part of the training data generation. The resulting neural-operator-based preconditioners are found to be competitive with standard numerical methods.
\end{abstract}

\tableofcontents

\section{Introduction}
Solving linear partial differential equations is a common operation in scientific computing. Discretisations of such equations typically lead to large sparse linear systems, which are then solved with Krylov methods. The convergence of a Krylov method depends critically on the choice of preconditioner. Classical preconditioners such as multi-grid~\cite{trottenberg2001multigrid} and multi-level~\cite{dolean2015domain} methods are well-established and effective approaches.

More recently, machine learning approaches have been put forward as an alternative to classical preconditioners. Examples include algebraic preconditioners~\cite{chen2025graph,häusner2025learning,häusner2024neural,li2024deep,li2023learning,ruelmann2018prospects,trifonov2026learning}, hybrid iterative methods~\cite{hu2025hybrid,kopaničáková2025deeponet,zhang2024blending}, and multigrid- and deflation-based learned preconditioners~\cite{azulay2023multigrid,kopaničáková2025leveraging,lerer2024multigrid,li2025neuralpreconditioning}. Since the solution operator to a linear PDE is given by a Green's function, some works have also used Green's functions as a starting point for machine-learning-based preconditioners, including~\cite{ichimura2020fast,xu2025neural}.

In this work, which follows on earlier work \cite{melchers2026when}, the approach we consider is that of using a machine learning model as a coarse correction, with a fixed smoother. This is similar to the approach of Kopaničáková~\etal\cite{kopaničáková2025leveraging}, but is at the same time complementary: the cited work learns a coarse space and performs the corresponding coarse solve correctly, while we fix the coarse space and learn the coarse correction on that space.

Previous work found that neural operators can be effective as coarse corrections inside two-level preconditioners, and that the Neural Green's Operator (NGO, \cite{melchers2026neural}) architecture is particularly suitable for this purpose: NGO-based coarse corrections can closely approximate exact coarse corrections in terms of Krylov iteration counts, and may be competitive with classical multigrid and multilevel methods in terms of solve time.

However, that work is limited to coarse discretisations of 2D problems, usually with a coarse space of dimension \(144\): experiments with larger coarse spaces and 3D problems reveal that while the same approach is still effective, poor computational scaling of the NGO architecture limits the effectiveness of NGO-based preconditioners in such cases. Furthermore, the 2D advection-diffusion test case is relatively simple, testing only on velocity fields that are constant in space.

In this work, we aim to address these limitations. First, we introduce a computationally more efficient Matrix-free NGO architecture to overcome the computational complexity limitation. Second, we develop a computationally efficient training procedure. Third, we evaluate the NGO-based coarse corrections on larger test problems, including 2D equations with a coarse space of dimension \(32^2 = 1024\), and 3D equations with coarse space of dimension \(32^3 = 32768\).

\subsection{Related work}
The use of Green's functions in deriving machine-learning-based approaches for preconditioning has also been considered by Xu \etal\cite{xu2025neural}: they train a neural network to approximate a Green's function, which is then discretised to construct a preconditioner. As mentioned earlier, Kopaničáková and Karniadakis~\cite{kopaničáková2025deeponet} also consider machine-learning-based preconditioning in a context of two-level preconditioners: there, a machine learning model is used to learn the coarse space in a two-level preconditioner. The coarse solve on that space is then performed exactly. This is in a sense complementary to our approach, as we fix the coarse space and learn to approximate the corresponding coarse solve. Dimola \etal\cite{dimola2025numerical} perform similar work: there, the goal of the neural operator is to learn the solution operator to a family of 3D linear PDEs, to be used as a preconditioner inside a mixed 1D-3D PDE.

\subsection{Outline}
\Cref{sec:background-notation} gives an overview of the two-level preconditioning approach and the NGO architecture, and fixes notation. \Cref{sec:model-architecture} defines the \emph{Matrix-free NGO} architecture, based on linear and parametrised linear U-Nets, which aims to address the high computational complexity of the NGO architecture. \Cref{sec:training} describes the methodology used to train the neural operators, and \cref{sec:datagen} details the way that training data is generated. \Cref{sec:preconditioning} describes the methodology used in evaluating the preconditioners. \Cref{sec:diffusion,sec:advection-diffusion} detail the results on two test problems (both in 2D as well as 3D), and \cref{sec:conclusion} gives concluding remarks.

\section{Background and notation}
\label{sec:background-notation}
\subsection{Two-level preconditioning}
\label{sec:background-2lvl}
We concern ourselves with the solution of families of linear PDEs:
\begin{subequations}
	\label{eq:family-linear-pdes}
	\begin{align}
		\mathcal{L}_\theta u(\vec{x}) &= f(\vec{x}) && \vec{x} \in \Omega \subset \R^d, \\
		\mathcal{B}_\theta u(\vec{x}) &= g(\vec{x}) && \vec{x} \in \partial\Omega.
	\end{align}
\end{subequations}
Here, \(\theta \in \Theta\) represents some abstract set of coefficients of the PDE, and can include e.g.~diffusion coefficients, velocity fields and so on. \(\mathcal{L}_\theta\) and \(\mathcal{B}_\theta\) are a differential operator and a boundary operator, respectively, assumed to be such that \cref{eq:family-linear-pdes} is a well-posed PDE.

A discretisation of \cref{eq:family-linear-pdes} results in a linear system
\begin{align*}
	\mat{A} \vec{u} &= \vec{b}, ~~ \mat{A} \in \R^{N \times N}.
\end{align*}
As these systems are typically large and sparse, they are often solved using iterative methods. Then, a good preconditioner is crucial to ensure that the iterative solver converges to the desired tolerance in a reasonable number of iterations. One class of preconditioning strategies is that of \emph{two-level preconditioners}, in which case the preconditioner consists of a \emph{smoother} \(\mat{M}^{-1}\) and a \emph{coarse correction} \(\mat{Q}\). Both \(\mat{M}^{-1}\) and \(\mat{Q}\) can be interpreted as approximations to \(\mat{A}^{-1}\), but with different spectral properties. While there are many ways to combine these two parts into a single preconditioner, we will only use the A-DEF1 combination (see Tang \etal\cite{tang2007theoretical}):
\begin{align}
	\label{eq:adef1}
	\mat{P}_{\text{A-DEF1}} &= \mat{Q} + \mat{M}^{-1}\left(\mat{I} - \mat{A}\,\mat{Q}\right).
\end{align}
A matrix-vector product of \(\mat{P}_{\text{A-DEF1}}\) with some vector \(\vec{v}\) can be interpreted as a predictor-corrector scheme:
\begin{align*}
	\tilde{\vec{w}} &= \mat{Q}\,\vec{v}, && \text{(prediction)} \\
	\vec{r} &= \vec{v} - \mat{A}\,\tilde{\vec{w}}, && \text{(compute residual)} \\
	\mat{P}_{\text{A-DEF1}}\vec{v} &= \tilde{\vec{w}} + \mat{M}^{-1}\vec{r}. && \text{(correction)}
\end{align*}
In this work, the smoother will be taken to be standard (e.g.~based on Jacobi or Gauss-Seidel iterations, or incomplete factorisations), while the coarse correction is the object of interest. A standard way of constructing such a coarse correction is by a \emph{Galerkin projection}: first, define a \emph{coarse basis} \(\mat{Z} \in \R^{N \times m}\) for \(m \ll N\), and then define the following:
\begin{subequations}
	\label{eq:coarse-correction}
	\begin{align}
		\label{eq:coarse-system}
		\mat{E} &= \mat{Z}\transpose \,\mat{A}\, \mat{Z}, && \text{(coarse system)} \\
		\label{eq:coarse-solve}
		\mat{Q} &= \mat{Z} \, \mat{E}^{-1} \, \mat{Z}\transpose. && \text{(coarse correction)}
	\end{align}
\end{subequations}
The combination of such coarse corrections with suitable smoothers can result in very effective preconditioners. One challenge is the presence of \(\mat{E}^{-1}\): since \(\mat{E}^{-1}\) is often too costly to form explicitly, each iteration of the iterative linear solver for \(\mat{A}\vec{u} = \vec{b}\) requires a linear solve with the matrix \(\mat{E}\). However, such solves do not have to be done exactly, as was also found by Tang \etal\cite{tang2007theoretical}.

In this work, we consider the problem of approximating the action of \(\mat{E}^{-1}\) with a neural network. To be specific, as we are interested in families of linear PDEs, we actually want a map \(\theta \mapsto \mat{C}(\theta) \approx \mat{E}^{-1}\), as the linear system \(\mat{A}\,\vec{u} = \vec{b}\), and therefore the coarse matrix \(\mat{E}\), depends on the PDE coefficients \(\theta\). As found in earlier work~\cite{melchers2026when}, Neural Green's Operators (NGOs) learn to approximate \(\mat{E}^{-1}\) when trained on PDE problems (i.e.~tuples of problems \((\theta, f, g)\) and their solutions \(u\)).

We build upon \cite{melchers2026when} in our methodology. Importantly, we train our models \emph{purely using PDE problems and solutions}. This means that models are not trained to approximate the action of \(\mat{E}^{-1}\), but to approximate the projection of PDE solutions onto the coarse basis. The effect of approximating projected solutions instead of \(\mat{E}^{-1}\) is small, as will be shown in \cref{sec:diff-effect-of-training}. Preconditioning-focused training strategies such as those presented by Dimola \etal\cite{dimola2025neural} are also not considered here.
\subsection{Neural Green's Operators}
The Neural Green's Operator (NGO,~\cite{melchers2026neural}) is a neural operator architecture targeted specifically at parametrised families of linear PDEs, i.e.~problems of the form given in \cref{eq:family-linear-pdes}. The Data NGO, which is the variant that we build upon in this work, can be derived as follows: first, the solution operator to \cref{eq:family-linear-pdes} can be written in terms of a Green's function \(G_\theta: \Omega \times \Omega \to \R\), such that
\begin{align}
	\label{eq:greens-function-family}
	u(\vec{x}) &= \int_\Omega G_\theta(\vec{x}, \vec{y}) \, f(\vec{y}) \, d\vec{y} + \int_{\partial\Omega} \widehat{\mathcal{B}}_\theta G_\theta(\vec{x}, \vec{y}) \, g(\vec{y}) \, d\vec{y},
\end{align}
where \(\widehat{\mathcal{B}}\) is a boundary operator, usually different from \(\mathcal{B}\), that can be found by partial integration. The Data NGO is now constructed to approximate \(G_\theta\) explicitly in terms of a set of basis functions \(\varphi_1, \dots, \varphi_m\):
\begin{align}
	\label{eq:ngo-ansatz}
	G_\theta(\vec{x}, \vec{y}) &\approx \sum_{i,j=1}^{m} \varphi_i(\vec{x}) \, \mat{C}_{ij}(\theta) \, \varphi_j(\vec{y}),
\end{align}
where the mapping \(\theta \mapsto \mat{C}(\theta)\) is approximated by a neural network called the \emph{system net}. The PDE parameters, which are assumed to be functions of \(\Omega\), are first discretised by computing inner products with the same basis functions \(\varphi_i\). By substituting \cref{eq:ngo-ansatz} into \cref{eq:greens-function-family}, we find that an NGO can be used to compute approximate PDE solutions by performing the following steps:
\begin{align*}
	\vec{f}_j
	 & = \int_\Omega \varphi_j(\vec{y})\,f(\vec{y}) \dy
	 & \text{integrate volumetric source term} \\
	 & + \int_{\partial\Omega} \widehat{\mathcal{B}}_\theta \varphi_j(\vec{y})\,g(\vec{y}) \dy,
	 & \text{integrate boundary source term}   \\
	\boldsymbol\theta_j
	 & = \int_{\Omega} \varphi_j(\vec{y})\,\theta(\vec{y}) \dy,
	 & \text{integrate PDE parameters}         \\
	\tilde{\vec{u}}_i
	 & = \sum_{j=1}^{m} \mat{C}_{ij}(\boldsymbol\theta)\,\vec{f}_j,
	 & \text{apply system net}                 \\
	\tilde{u}(\vec{x})
	 & = \sum_{i=1}^{m} \varphi_i(\vec{x})\,\tilde{\vec{u}}_i.
	 & \text{expand in trial basis}
\end{align*}
In previous work, Neural Green's Operators were found to be a suitable architecture for approximating solutions to parametrised linear PDEs~\cite{melchers2026neural}. The same work identifies that NGOs can be used to precondition discretisations of PDEs: in a finite-difference discretation, we can construct a preconditioner by evaluating the Green's function on the discretisation points \(\vec{x}_k, k = 1, \dots, N\):
\begin{align*}
	(\mat{P}_{\text{NGO}})_{kl} = \sum_{i,j=1}^{m} \varphi_i(\vec{x}_k) \, \mat{C}_{ij}(\boldsymbol\theta) \, \varphi_j(\vec{x}_l),
\end{align*}
which can be written as \(\mat{P}_{\text{NGO}} = \mat{Z} \, \mat{C}(\boldsymbol\theta) \, \mat{Z}\transpose\) where \(\mat{Z}_{ki} = \varphi_i(\vec{x}_k)\). This preconditioner has a very similar form to that of the coarse correction in \cref{eq:coarse-correction}, where the coarse basis \(\mat{Z}\) is derived from the NGO basis functions \(\varphi_i\), and the matrix \(\mat{C}(\boldsymbol\theta)\) approximates \(\mat{E}^{-1}\). These similarities between NGOs and coarse corrections were found to result in improved performance of NGOs as preconditioners when compared to other neural operator architectures~\cite{melchers2026when}. However, both earlier works are limited to relatively small problems due to the computational cost of the training data generation as well as that of the NGO itself.

\FloatBarrier
\section{Model architecture}
\label{sec:model-architecture}
The first problem we need to overcome is the fact that in a regular NGO~\cite{melchers2026neural}, the output is a dense matrix \(\mat{C} \in \R^{m \times m}\): one application of the NGO requires an inefficient \(\O{m^2}\) matrix-vector product, and the memory footprint of this matrix limits the size of the coarse space. As is often the case for preconditioners in linear solvers, the matrix \(\mat{C}\) does not need to be computed fully: to be used inside a preconditioner, it suffices to be able to compute matrix-vector products \(\vec{v} \mapsto \mat{C}\mat{v}\). Therefore, our first objective is to replace the system network \(\boldsymbol\theta \mapsto \mat{C}(\boldsymbol\theta)\) in an NGO by a parametrised map \((\boldsymbol\theta, \vec{v}) \mapsto \mathrm{NN}(\boldsymbol\theta, \vec{v})\) which is linear in \(\vec{v}\), but nonlinear in \(\boldsymbol\theta\). Then, for a fixed \(\boldsymbol\theta\), the map \(\vec{v} \mapsto \text{NN}(\boldsymbol\theta, \vec{v})\) is linear.

In this section, we derive such an architecture, and perform a preliminary performance comparison to the regular Data NGO architecture and exact coarse solves using sparse LU decompositions. \Cref{sec:linear-unet} describes a basic linear U-Net, which can be used as a linear operator. \Cref{sec:sym-pd-unets} describes how to constrain such a linear U-Net so that the corresponding linear operator is self-adjoint, positive definite, or symmetric positive definite. \Cref{sec:param-linear-unets} extends the linear U-Net to allow for parametrised linear problems. Finally, \cref{sec:semilinear-unet-performance} gives a brief performance comparison.

\subsection{Linear U-Nets}
\label{sec:linear-unet}
Before replacing the full system network \(\boldsymbol\theta \mapsto \mat{C}(\boldsymbol\theta)\), we first consider the problem of replacing a single dense matrix \(\mat{C} \in \R^{m \times m}\) by a memory-efficient linear operator. In an exact coarse solve, we may factorise the coarse system matrix \(\mat{E} = \mat{L}\mat{U}\) and perform the matrix-vector product \(\mat{E}^{-1}\vec{v}\) by backward and forward substitutions. Alternatively, the coarse solve may be done inexactly by application of a Krylov method or multigrid method. Particularly, multigrid methods bear some similarities to the U-Net architecture (see Ronneberger \etal\cite{ronneberger2015unet}), a link that has previously been identified in works such as \cite{azulay2023multigrid,godé2024comparison,he2024mgno,hsieh2019learning,özbay2021poisson}.

\begin{figure}
	\centering
	\includegraphics[scale=0.5]{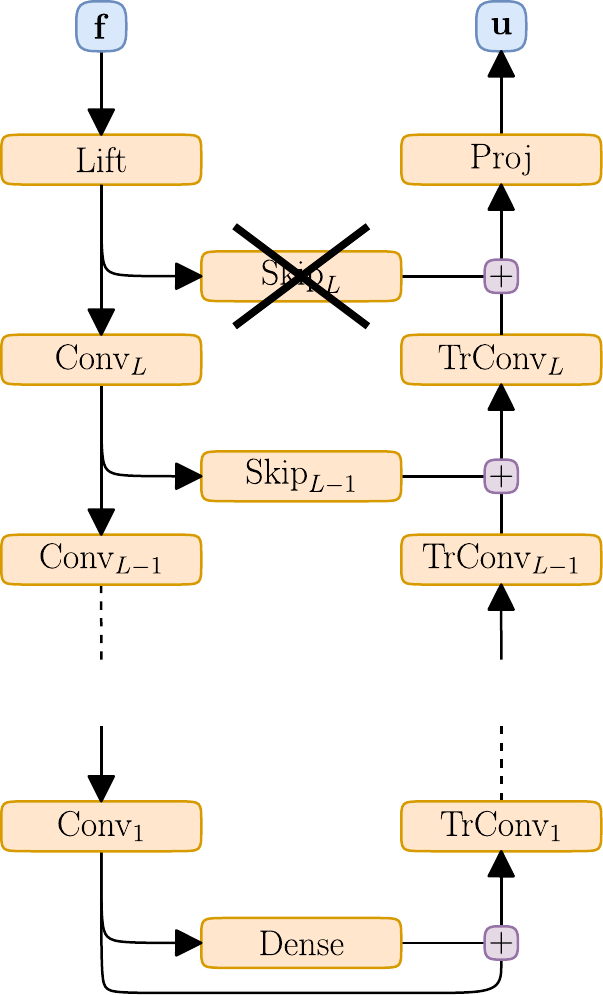}
	\caption{Architecture of a linear U-Net for linear PDEs in 2D/3D. The first skip-connection, \(\skp_L\) is crossed out, as this skip-connection is present in the formulation but disabled in our experiments.}
	\label{fig:linear-unet}
\end{figure}

In this work, we will use the U-Net architecture as a starting point to construct computationally efficient Matrix-free NGOs. The architecture of a linear U-Net is shown in \cref{fig:linear-unet}. Let the input \(\vec{f}\) have shape \(k \times m_L \times m_L\) (for a 2D PDE), where \(k\) is the number of channels (here \(k = 1\)) and \(m_L\) is the number of basis functions along one axis. A linear U-Net consists of the following layers:
\begin{itemize}
	\item A \emph{lifting} \(\lft: \R^{k \times m_L \times m_L} \to \R^{C \times m_L \times m_L}\) that acts on each point individually, i.e.~is parametrised by a \(k \times C\) matrix.
	\item A total of \(L\) \emph{convolutions} \(\cnv_l: \R^{C \times m_l \times m_l} \to \R^{C \times m_{l-1} \times m_{l-1}}\) for \(l = 1, 2, \dots, L\). Each convolution has kernel size and stride equal to \(2 \times 2\) (meaning that \(m_l = 2m_{l-1}\)), and is parametrised by a \(C \times C \times 2 \times 2\) array.
	\item Pointwise \emph{skip-connections} \(\skp_l: \R^{C \times m_l \times m_l} \to \R^{C \times m_l \times m_l}\), parametrised by \(C \times C\) matrices.
	\item At the coarsest level, a \emph{dense layer} \(\dense: \R^{C \times m_0 \times m_0} \to \R^{C \times m_0 \times m_0}\) parametrised by a \(C \times m_0 \times m_0 \times C \times m_0 \times m_0\) array. In this work, \(m_0 = 1\).
	\item For each convolution, there is also a \emph{transpose convolution} \(\trcnv_l: \R^{C \times m_{l-1} \times m_{l-1}} \to \R^{C \times m_l \times m_l}\).
	\item Finally, the output \(\vec{u}\) is produced by a \emph{projection} mapping \(\prj: \R^{C \times m_L \times m_L} \to \R^{k' \times m_L \times m_L}\). Similar to the lifting, the projection acts pointwise and is parametrised by a \(C \times k'\) matrix.
\end{itemize}
In equation form, the relations are as follows (also see \cref{fig:linear-unet}):
\begin{subequations}
	\label{eq:linear-unet}
	\begin{align}
		\label{eq:linear-unet-1}
		\vec{u}
		 & = \left( \prj \circ \unt_L \circ \lft \right)(\vec{f})                             \\
		\label{eq:linear-unet-2}
		\unt_l(\vec{x})
		 & = \left( \trcnv_l \circ \unt_{l-1} \circ \cnv_l \right)(\vec{x}) + \skp_l(\vec{x}) \\
		\label{eq:linear-unet-3}
		\unt_0(\vec{x})
		 & = \dense(\vec{x}) + \vec{x}.
	\end{align}
\end{subequations}
The first skip-connection, \(\skp_L\), was disabled as this was found to significantly decrease the computational cost of the model without sacrificing preconditioner accuracy.

\subsection{Symmetric and positive definite linear U-Nets}
\label{sec:sym-pd-unets}
The linear operator represented by a U-Net will be used inside a preconditioner for Krylov methods. Some Krylov methods, notably CG and MINRES, require that the preconditioner is symmetric and positive definite (SPD). Furthermore, for self-adjoint elliptic PDEs, the ground-truth operator is usually SPD, meaning that enforcing this property in the U-Net may be helpful as an inductive bias.

For completeness, we can define U-Nets to be symmetric, positive definite, or both\footnote{We consider a real matrix \(\mat{A}\) to be positive definite if \(\vec{x}\transpose\,\mat{A}\,\vec{x} > 0\) for all \(\vec{x} \neq \vec{0}\). This does not require that \(\mat{A}\) is symmetric.}. To ensure any of these properties, we enforce that \(\prj = \lft\transpose\), i.e.~that the lifting and projection are the adjoint of one another. Similarly, each convolutional layer is required to be the adjoint of the corresponding transpose convolutional layer: \(\trcnv_l = \cnv_l\transpose\) for each \(l = 1, 2, \dots, L\).

These two identities are enforced by weight-tying (for details, see \cref{sec:unet-adjoint}). We then also need \(\skp_l\) and \(\dense\) to be symmetric, positive definite, or SPD, respectively. We enforce these as:
\begin{subequations}
	\begin{align}
		\label{eq:A-sym}
		\mat{A}_{\text{sym}} &= \mat{S} + \mat{S}\transpose, && \text{(symmetric)} \\
		\label{eq:A-pos}
		\mat{A}_{\text{pos}} &= \mat{L}\transpose\mat{L} + \mat{U} - \mat{U}\transpose, && \text{(positive definite)} \\
		\label{eq:A-spd}
		\mat{A}_{\text{spd}} &= \mat{L}\transpose\mat{L}. && \text{(symmetric positive definite)}
	\end{align}
\end{subequations}
Here, \(\mat{S} \in \R^{C \times C}\), \(\mat{L} \in \R^{C \times C}\), and/or \(\mat{U} \in \R^{C \times C}\) are the trainable parameters: this way, the relevant properties are guaranteed to hold regardless of how the parameters are updated during training. Note that the matrices \(\mat{S}\), \(\mat{L}\), and \(\mat{U}\) are not required to have any additional algebraic properties. For example, any symmetric matrix \(\mat{A}_{\text{sym}}\) can be expressed as in \cref{eq:A-sym} with \(\mat{S}\) lower triangular, but \(\mat{S}\) is allowed to be any arbitrary \(C \times C\) matrix and is not required to be lower triangular.

\begin{remark}
	In general, the combined preconditioner \(\mat{P}_{\text{A-DEF1}}\) is not SPD, even when \(\mat{A}\), \(\mat{M}^{-1}\), and \(\mat{Q}\) are SPD. Nonetheless, the combined A-DEF1 preconditioner is still an effective preconditioner for CG, as shown by Tang \etal\cite{tang2009comparison}. As such, the argument that the linear U-Net must be SPD in order to precondition CG is not entirely rigorous. However, the results of Tang \etal only include cases where \(\mat{Q}\) is symmetric positive semi-definite, and the same work shows that preconditioner effectiveness generally deteriorates if the coarse solves are performed inexactly. For these reasons, we choose to study the effect that the algebraic properties of the U-Net have on the convergence of CG in \cref{sec:diffusion-effect-of-constraints}.
\end{remark}

\subsection{Parametrised linear U-Nets}
\label{sec:param-linear-unets}
\begin{figure}
	\centering
	\includegraphics[scale=0.5]{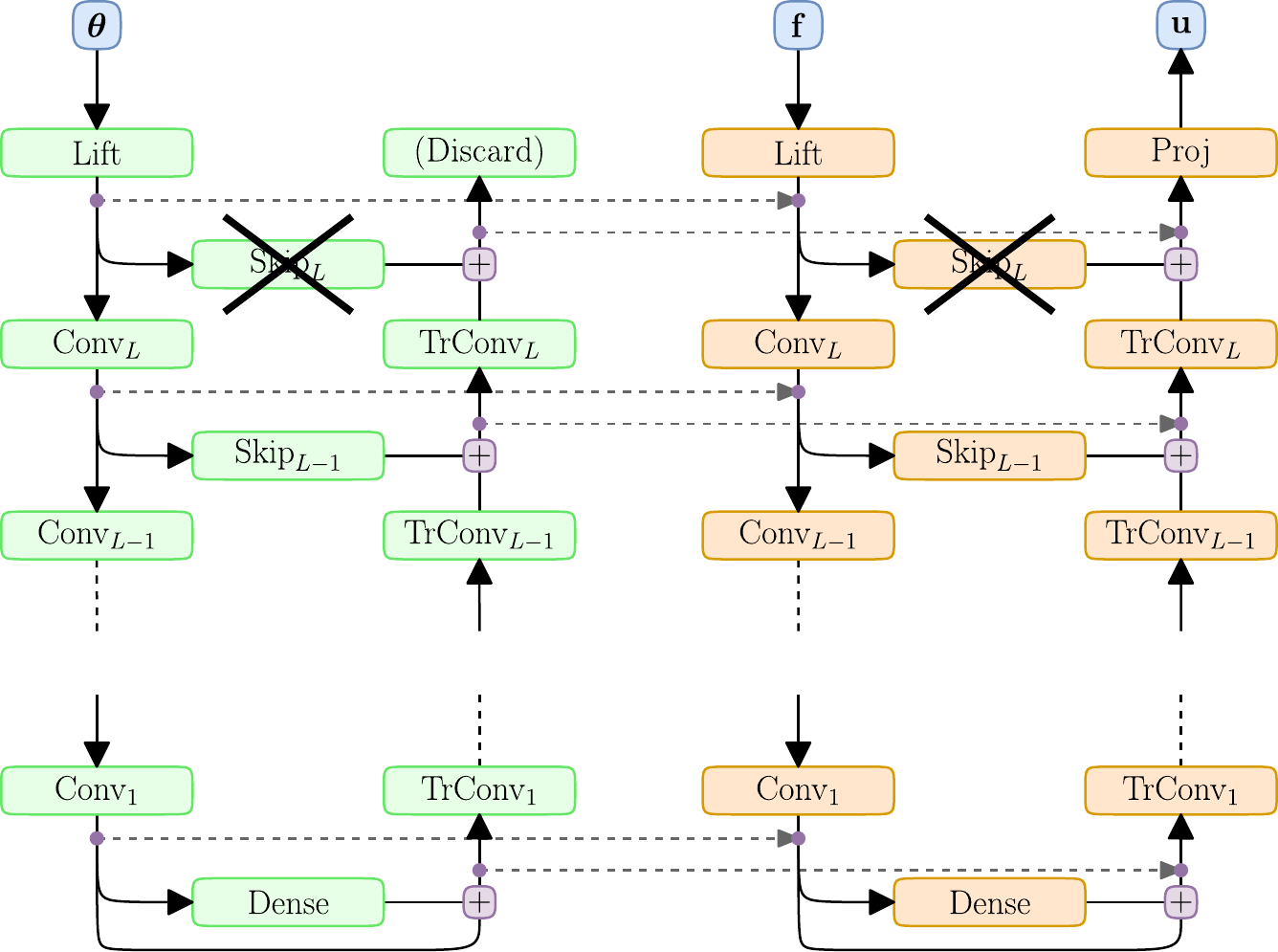}
	\caption{Architecture of a parametrised linear U-Net for parametrised linear PDEs in 2D/3D}
	\label{fig:semilinear-unet}
\end{figure}

The above linear U-Net architecture allows for training a single linear operator, and therefore to solve a single linear PDE. In practice, such PDEs may be parametrised by coefficients, on which the solution has a nonlinear dependence. For such families of PDEs, the coarse solution operator \(\mat{E}^{-1}\), which is still a linear operator, depends nonlinearly on the PDE coefficients. To embed this parametrised-linear structure in the U-Net architecture, we introduce additional layers \(\pwpre_l\) and \(\pwpost_l\) in the U-Net that perform pointwise multiplications. The multipliers are not trainable parameters, but are instead computed using a second U-Net, which is nonlinear but depends only on the PDE coefficients \(\boldsymbol\theta\). This approach is similar to that of Fusion-DeepONets~\cite{peyvan2025fusiondeeponet}, and bears resemblance to earlier work on FiLM layers~\cite{perez2018film}.
\begin{align*}
	\vec{u}
	 & = \prj \circ \pwpost_L \circ \unt_l \circ \pwpre_L \circ \lft(\vec{f}) \\
	\unt_l(\vec{x})
	 & = \trcnv_l \circ \pwpost_{l-1} \circ \unt_{l-1} \circ \pwpre_{l-1} \circ \cnv_l(\vec{x}) + \skp_l(\vec{x}) \\
	\unt_0(\vec{x})
	 & = \dense(\vec{x}) + \vec{x}.
\end{align*}
The architecture is shown in \cref{fig:semilinear-unet}. The pointwise multiplication factors \(\pwpre_l\) and \(\pwpost_l\) are taken to be the intermediate vectors of the nonlinear U-Net, of which \(\boldsymbol\theta\) is the only input. To avoid issues involving exploding or vanishing gradients, the multiplication factors should be restricted to an interval \([a, b] \subset \R\) with \(0 < a < b < \infty\). This is done by application of a pointwise activation function \(\tau : \R \to [a, b]\). In this work, we chose \(\tau(x) = 2^{\text{softsign}(x)}\) where \(\text{softsign}(x) = \frac{x}{1 + |x|}\). We have \(\text{softsign}(x) \in (-1, 1)\) and therefore \(\tau(x) \in (\frac{1}{2}, 2)\).

\Cref{alg:semilinear-unet} expresses the action of a parametrised linear U-Net in pseudocode. Here, the layers with an ``nl'' superscript are nonlinear, meaning that they include biases and ReLU activations. The layers with a ``lin'' superscript are linear, i.e.~without biases or activation functions. If the linear U-Net is required to be symmetric, positive definite, or SPD, then lines \ref{line:linear-unet-postmult1} and \ref{line:linear-unet-postmult2} must be changed to use \(\pwpre_l\) instead of \(\pwpost_l\).
\begin{algorithm}
	\caption{The action of a parametrised linear U-Net on a pair of inputs \((\boldsymbol\theta, \vec{f})\), expressed in pseudocode.}
	\label{alg:semilinear-unet}
	\begin{algorithmic}[1]
		\Function{apply\_nonlinear\_unet}{\(\boldsymbol\theta\)}
			\State \(\vec{v}_{1,L} = \lft^{\text{nl}}(\boldsymbol\theta)\)
			\For{\(l = L, L - 1, ..., 1\)}
				\State \(\vec{v}_{1,l-1} = \cnv_l^{\text{nl}}(\vec{v}_{1,l})\)
			\EndFor
			\State \(\vec{v}_{2,0} = \dense^{\text{nl}}(\vec{v}_{1,0}) + \vec{v}_{1,0}\)
			\For{\(l = 1, 2, \dots, L\)}
				\State \(\vec{v}_{2,l} = \trcnv_l^{\text{nl}}(\vec{v}_{2,l-1}) + \skp_l^{\text{nl}}(\vec{v}_{1,l})\)
			\EndFor
			\Return the arrays \(\pwpre_l = \tau\left( \vec{v}_{1,l} \right)\) and \(\pwpost_l = \tau\left( \vec{v}_{2,l} \right)\)
		\EndFunction
		\algstore{state}
	\end{algorithmic}
	\begin{algorithmic}[1]
		\algrestore{state}
		\Function{apply\_linear\_unet}{\(\vec{f}, \left\{ \pw_l^{(\text{pre,post})}~\big|~l = 0, 1, \dots, L \right\}\)}
			\State \(\vec{x}_{1,L} = \lft^{\text{lin}}(\vec{f})\)
			\For{\(l = L, L - 1, ..., 1\)}
				\State \(\vec{x}_{1,l-1} = \cnv_l^{\text{lin}}\left( \vec{x}_{1,l}  \odot \pwpre_{l}\right)\)
				\label{line:linear-unet-premult1}
			\EndFor
			\State \(\hat{\vec{x}}_{1,0} = \vec{x}_{1,0} \odot \pwpre_0\)
			\label{line:linear-unet-premult2}
			\State \(\vec{x}_{2,0} = \left( \dense^{\text{lin}}(\hat{\vec{x}}_{1,0}) + \hat{\vec{x}}_{1,0} \right) \odot \pwpost_0\)
			\label{line:linear-unet-postmult1}
			\For{\(l = 1, 2, \dots, L\)}
				\State \(\vec{x}_{2,l} = \left( \trcnv_l^{\text{lin}}\left( \vec{x}_{2,l-1}\right) + \skp_l^{\text{lin}}(\vec{x}_{1,l}) \right) \odot \pwpost_{l}\)
				\label{line:linear-unet-postmult2}
			\EndFor
			\State \Return \(\prj^{\text{lin}}(\vec{x}_{2,L})\)
		\EndFunction
	\end{algorithmic}
\end{algorithm}

\subsection{Performance comparison}
\label{sec:semilinear-unet-performance}
Since the goal of the Matrix-free NGO architecture is to improve computational performance, this section performs a brief comparison of the computational cost of the Data NGO as used in~\cite{melchers2026neural} and the Matrix-free NGO as described here. Since the NGO will be used as a coarse correction inside a two-level preconditioner, the comparison also includes exact sparse linear solves and multigrid cycles, which are used as a baseline.

The computational cost of a preconditioner can be split into two steps: the ``setup'' step, which involves the construction of the preconditioner, and the ``apply'' step, which is a single matrix-vector product with the preconditioner. In a linear solve, the setup step is only performed once, while the apply step is performed multiple times, usually once per iteration of the preconditioned Krylov method.

\Cref{tab:perf-ngo-vs-lu} shows the setup and apply costs of three different approaches for the coarse solves: an exact sparse solve using an LU decomposition, an AMG V-cycle using Gauss-Seidel pre- and post-smoothing in PyAMG, a Data NGO as in Melchers \etal\cite{melchers2026when}, and a Matrix-free NGO. Setup times are reported on both 2D and 3D problems where the coarse space has dimension \(32^2 = 1024\) and \(32^3 = 32768\), respectively (the exact coarse basis is described in \cref{sec:coarse-space}). The U-Nets of the Matrix-free NGO have \(L = 5\). From this table, we can see the following:
\begin{itemize}
	\item Exact coarse solves with LU factorisations are computationally costly to set up, but very fast to evaluate on CPUs. On GPUs, the sequential nature of both the factorisation and the backward/forward substitutions mean that both the setup and application are relatively slow.
	\item Using AMG (which is not an exact solve), the setup phase is much faster than with an LU decomposition, especially in 3D. Performing the coarse correction, which then amounts to performing a single V-cycle, is slower than an LU solve in 2D, but faster in 3D. Note that the GPU timings are omitted as PyAMG only supports CPU execution.
	\item The Data NGO, which outputs a dense matrix \(\mat{C} \approx \mat{E}^{-1}\), is fast to apply as a single application of the preconditioner is simply a matrix-vector product with a dense matrix. This step is especially suitable for parallel execution on GPUs. However, this comes at the cost of very high setup cost and very high memory usage. On a 3D problem, the performance of the Data NGO could not be evaluated due to memory limitations.
	\item For a Matrix-free NGO, the setup and application steps both involve similar amounts of work: the setup step applies the nonlinear U-Net to the inputs \(\boldsymbol\theta\) to produce the pointwise multipliers \(\pwpre_l\) and \(\pwpost_l\). The application of the preconditioner then involves applying the linear U-Net to the right-hand-side vector. Both of these steps are relatively efficient (although the apply step in 2D is still much slower than LU and AMG), and begin to benefit from parallelisation on GPUs when applied to larger 3D problems.
\end{itemize}
Note that these performance comparisons were done with \(C = 48\) channels in the NGOs. Of course, the actual computational cost increases with the parameter \(C\), meaning that more complicated problems that require more hidden channels will also result in slower preconditioners. As such, the results of \cref{tab:perf-ngo-vs-lu} are only meant as an indication of the relative performance that may be expected.
\begin{table}
	\centering
	\caption{
		Performance comparison between Data NGOs, Matrix-free NGOs, and LU factorisations, and AMG V-cycles when used as a coarse correction inside a two-level preconditioner. Note that times for 2D problems are given in milliseconds, whereas times for 3D problems are given in seconds.
	}
	\label{tab:perf-ngo-vs-lu}
	\begin{tabular}{ll rr rr}
		\toprule
		\multirow{2}*{Model} & \multirow{2}*{Step} & \multicolumn{2}{c}{2D time [ms]} & \multicolumn{2}{c}{3D time [s]} \\
		& & CPU & GPU & CPU & GPU \\
		\midrule
		\multirow{2}*{LU fact.}
		& Setup &   6.391 &  7.753 & 32.473 & 31.173 \\
		& Apply &   0.075 &  9.755 &  0.063 &  5.086 \\
		\midrule
		\multirow{2}*{AMG V-cycle}
		& Setup &   2.833 &      - &  0.201 &      - \\
		& Apply &   0.313 &      - &  0.029 &      - \\
		\midrule
		\multirow{2}*{Data NGO}
		& Setup & 515.552 & 87.575 &      - &      - \\
		& Apply &   0.023 &  0.062 &      - &      - \\
		\midrule
		\multirow{2}*{Matrix-free NGO}
		& Setup &   1.400 &  3.828 &  0.029 &  0.021 \\
		& Apply &   1.147 &  3.140 &  0.028 &  0.016 \\
		\bottomrule
	\end{tabular}
\end{table}

\section{Methodology}
\FloatBarrier
\subsection{Training procedure}
\label{sec:training}
While the matrix-free operator architecture of \cref{sec:model-architecture} allows for computationally more efficient evaluation of the resulting preconditioners, training a model is often still a computationally costly procedure. Notably, training a neural operator to approximate solutions to PDEs is typically done using a dataset of PDE problems and their solutions. Generating such a dataset may require a very large amount of compute, as each sample of the dataset requires assembling and solving a PDE. Two alternative methods have appeared that allow training a neural operator without solving PDEs to generate training data: the first is that of \emph{physics-informed machine learning}~\cite{bischof2026hypino,karniadakis2021physics}, in which the neural operator is trained to minimise not the error in the solution, but the residual in the PDE. Although physics-informed machine learning omits expensive PDE solves, the resulting neural operator training problem is often ill-conditioned, requiring preconditioning to ensure that the model can be trained efficiently \cite{deryck2024operator,liu2024preconditioning}. The second is the \emph{method of manufactured solutions}~\cite{bischof2026hypino,chen2024dataefficient,hasani2025generating}, in which random smooth PDE solutions are generated and the corresponding right-hand-side terms are computed by differentiating the solution.

\Cref{alg:data-gen-strategies} shows these three different training strategies in pseudocode. The \textsc{train\_solutions} method is the only method that requires solving PDEs to generate training data, while the alternatives \textsc{train\_physics\_informed} and \textsc{train\_manufactured} only require evaluations of \(\mathcal{L}\) and \(\mathcal{B}\), and are therefore expected to be faster in generating the dataset.

\begin{algorithm}
	\caption{The three main strategies for training a neural operator to approximate solutions to the PDE \(\mathcal{L}_\theta u = f\) with boundary conditions \(\mathcal{B}_\theta u = g\) for varying \(\theta\), \(f\), and \(g\). Here, \(d\), \(d_1\), and \(d_2\) are arbitrary ``distance-like functions'', such as absolute (squared) errors like \(d(\tilde{y}, y) = \norm{\tilde{y} - y}^2\) or relative errors like \(d(\tilde{y}, y) = \frac{1}{\norm{y}^2}\norm{\tilde{y} - y}^2\) for appropriate norms \(\norm{\cdot}\).}
	\label{alg:data-gen-strategies}
	\begin{algorithmic}[1]
		\Function{train\_solutions}{}
		\For{\(i = 1, \dots, N\)}
			\Comment{Data generation}
			\State Sample random coefficients \(\theta_i\)
			\State Sample random right-hand-side terms \(f_i, g_i\)
			\State Solve \(\mathcal{L}_{\theta_i} u_i = f_i, \mathcal{B}_{\theta_i} u_i = g_i\)
		\EndFor
		\State Train model to minimise
		\Comment{Training}
		\begin{align}
			\text{Loss} = \frac{1}{N}\sum_{i=1}^{N} d\left( \text{NN}(\theta_i, f_i, g_i), u_i \right).
		\end{align}
		\EndFunction
	\end{algorithmic}
	\begin{algorithmic}[1]
		\Function{train\_physics\_informed}{}
		\For{\(i = 1, \dots, N\)}
			\Comment{Data generation}
			\State Sample random coefficients \(\theta_i\)
			\State Sample random right-hand-side terms \(f_i, g_i\)
		\EndFor
		\State Train model to minimise
		\Comment{Training}
		\begin{align}
			\text{Loss} = \frac{1}{N}\sum_{i=1}^{N} \lambda_1d_1\left( \mathcal{L}_{\theta_i}\text{NN}(\theta_i, f_i, g_i), f_i \right) + \lambda_2d_2\left( \mathcal{B}_{\theta_i}\text{NN}(\theta_i, f_i, g_i), g_i \right).
		\end{align}
		\EndFunction
	\end{algorithmic}
	\begin{algorithmic}[1]
		\Function{train\_manufactured}{}
		\For{\(i = 1, \dots, N\)}
			\Comment{Data generation}
			\State Sample random coefficients \(\theta_i\)
			\State Sample random solutions \(u_i\)
			\State Evaluate \(f_i = \mathcal{L}_{\theta_i}u_i\) and \(g_i = \mathcal{B}_{\theta_i}u_i\)
		\EndFor
		\State Train model to minimise
		\Comment{Training}
		\begin{align}
			\text{Loss} = \frac{1}{N}\sum_{i=1}^{N} d\left( \text{NN}(\theta_i, f_i, g_i), u_i \right).
		\end{align}
		\EndFunction
	\end{algorithmic}
\end{algorithm}

In this work, we use a variant on the method of manufactured solutions to generate training data. However, our approach differs slightly from that of the earlier work in \cite{bischof2026hypino,chen2024dataefficient,hasani2025generating}. Firstly, Hasani and Ward~\cite{hasani2025generating} represent the solution \(u\) as a linear combination of eigenfunctions of the differential operator \(\mathcal{L}\). This is actually not strictly necessary for the strategy to work, and as such we do not use this formulation and represent \(u\) in terms of a Fourier series, regardless of the eigenfunctions of \(\mathcal{L}\). Second, generating training data using the method of manufactured solutions is sufficiently fast that we may completely omit the generation of a dataset altogether. Instead, we generate training data while training the model: every time that a batch of PDE problems and solutions is needed to pass to the neural operator, we simply generate such a batch of problems using manufactured solutions, rather than sampling them from some pre-defined dataset. Intuitively, this can be considered as the limiting case of training on an arbitrarily large dataset, so that the training procedure can be considered to be converged without ever training the model on the same dataset sample twice. The effects of this training procedure compared to a more traditional dataset-based approach are investigated in \cref{sec:advdiff-training-data}.

The models are trained using the SOAP optimiser~\cite{vyas2025soap} using ReduceLROnPlateau scheduling. The fact that batches of training data are generated inside the model training loop has some effects on the training procedure. For one, the notion of an ``epoch'' (i.e.~a training step in which every sample of the dataset is trained on) is no longer defined as we do not have a fixed training dataset. Similarly, we do not have a training / validation / testing split, and therefore no way to define, let alone detect or avoid, overfitting. This also requires some modifications of the learning rate scheduler, which is usually updated every epoch. In our training procedure, we update the learning rate scheduler after every batch, but use a smoothed loss history.

Pseudocode for the training algorithm is shown in \cref{alg:training}. The update \cref{eq:ema-smoothing} is such that the quotient \(\tilde{\ell}_k / w_k\) is an exponentially weighted average of the losses \(\ell_1, \dots, \ell_k\). The parameter \(M > 1\) determines the decay rate of the smoothing: in the weighted average, the combined weight of the last \(M\) losses \(\ell_{k-M + 1}, \dots, \ell_k\) is approximately \(1 - \frac{1}{e}\), meaning that \(M\) represents the `window size' of the averaging operator. In our experiments, \(M\) is set to \(200\). The learning rate scheduler uses the same value as its `patience', i.e.~after how many iterations the learning rate is decreased if the loss does not decrease during this time. Note that the arrays \(\boldsymbol\Theta_k, \mat{F}_k, \mat{U}_k, \tilde{\mat{U}}_k\) in \cref{alg:training} are all interpreted as coefficients expressing relevant fields in terms of the basis of the NGO: importantly, during the training loop no pointwise values of functions are used. The loss function is therefore also the relative error in the 2-norm of the coefficients.

\begin{algorithm}
	\caption{Training algorithm}
	\label{alg:training}
	\begin{algorithmic}[1]
		\Function{train\_model}{model}
			\State Initialise \(\tilde{\ell}_0 = w_0 = 0\)
			\For{\(k = 1, 2, \dots\)}
				\State Generate a batch \(\boldsymbol\Theta_k, \mat{F}_k, \mat{U}_k\)
				\State Compute approximate solution: \(\tilde{\mat{U}}_k = \text{model}(\boldsymbol\Theta_k, \mat{F}_k)\)
				\Comment{Forward pass}
				\State Compute loss: \(\ell_k = \frac{\Vert \tilde{\mat{U}}_k - \mat{U}_k \Vert^2}{\Vert \mat{U}_k \Vert^2}\)
				\State Compute the gradient of \(\ell_k\) w.r.t. the model parameters
				\Comment{Backward pass}
				\State Perform a step of the SOAP optimiser
				\State Update smoothed loss:
				\Comment{LR scheduling}
				\begin{align}
					\label{eq:ema-smoothing}
					\tilde{\ell}_k = \left(1 - \tfrac{1}{M}\right)\tilde{\ell}_{k-1} + \tfrac{1}{M}\ell_k, \quad w_k = \left(1 - \tfrac{1}{M}\right)w_{k-1} + \tfrac{1}{M}.
				\end{align}
				\State Apply learning rate scheduler with smoothed loss \(\tilde{\ell}_k / w_k\)
				\If{the learning rate is less than \(\mathrm{lr}_{\min}\)}
					\Return
				\EndIf
			\EndFor
		\EndFunction
	\end{algorithmic}
\end{algorithm}

\begin{remark}
	The three training strategies described in \cref{alg:data-gen-strategies} are all targeted at training a mapping from PDE problems to their solutions. As the goal of our models is to be an effective \emph{preconditioner}, other training strategies aimed specifically at preconditioning are also possible. An example of this is the Krylov-based training of Dimola \etal\cite{dimola2025neural}, which finds that a fine-tuning stage with a specialised loss function can greatly improve preconditioner effectiveness, although this of course comes with increased training time.
\end{remark}

\FloatBarrier
\subsection{Data generation}
\label{sec:datagen}
As described in \cref{sec:training}, we use the method of manufactured solutions to train our neural operators. In order to train the neural operators, we must therefore generate random PDE coefficients \(\theta\) and PDE solutions \(u\). Furthermore, the inputs to the NGO consist of \(L^2\) inner products between the PDE coefficients and the NGO's basis functions.

Given a PDE \(\mathcal{L}_\theta u = f\) with boundary conditions \(\mathcal{B}_\theta u = g\), a Matrix-free NGO performs the following computational steps:
\begin{subequations}
	\label{eq:matrix-free-ngo-steps}
	\begin{align}
		\label{eq:mfngo-step1}
		\vec{f}_j
		 & = \int_\Omega \varphi_j(\vec{y})\,f(\vec{y}) \dy
		 & \text{integrate volumetric source term} \\
		\nonumber
		 & + \int_{\partial\Omega} \widehat{\mathcal{B}}_\theta \varphi_j(\vec{y})\,g(\vec{y}) \dy,
		 & \text{integrate boundary source term}   \\
		\label{eq:mfngo-step2}
		\boldsymbol\theta_j
		 & = \int_{\Omega} \varphi_j(\vec{y})\,\theta(\vec{y}) \dy,
		 & \text{integrate PDE parameters}         \\
		\label{eq:mfngo-step3}
		\tilde{\vec{u}}_i
		 & = \text{UNet}(\boldsymbol\theta, \vec{f}),
		 & \text{apply U-Nets}                     \\
		\label{eq:mfngo-step4}
		\tilde{u}(\vec{x})
		 & = \sum_{i=1}^{m} \varphi_i(\vec{x})\,\tilde{\vec{u}}_i,
		 & \text{expand in trial basis}
	\end{align}
\end{subequations}
where \(\widehat{\mathcal{B}}_\theta\) is a boundary operator, usually different from \(\mathcal{B}_\theta\), that can be found using integration by parts. These steps show that the NGO's approximate solution \(\tilde{u}\) depends on the right-hand side terms \(f\) and \(g\) only through the discretised right-hand-side vector \(\vec{f}\), which can therefore be assembled without knowledge of the NGO (as long as the basis \(\varphi_i\) is fixed). The same goes for the discretised parameters \(\boldsymbol\theta\). Therefore, the computations of \cref{eq:mfngo-step1,eq:mfngo-step2} can be performed simultaneously with the generation of the functions \(f, g, \theta\).

To train the NGO, it is typical to define the loss function based on the \(L^2\) error between the true and predicted solution functions. However, in this work we use the approach of Bahmani \etal\cite{bahmani2025resolution}: instead of approximating the \emph{function} \(L^2\) error on a quadrature rule, we (1) project the true solutions \(u\) onto the basis \(\varphi_i\), and (2) train the NGO to minimise the \emph{vector} \(\ell^2\) error in the coefficients of that projection. Similar to the assembly of \(\vec{f}\) and \(\boldsymbol\theta\), the computation of the projected coefficients \(\vec{u}\) can be done efficiently by making use of the tensor structure present.

A representation of the data generation algorithm in pseudocode is given in \cref{alg:datagen}.
\begin{algorithm}
	\caption{Data generation algorithm. For simplicity, indexing is written for 2D problems.}
	\label{alg:datagen}
	\begin{algorithmic}[1]
		\Function{generate\_batch\_2D}{\(B, \boldsymbol{\psi}, \boldsymbol{\varphi}\)}
		\State \(B \in \N\): batch size
		\State \(\boldsymbol{\psi}\): basis functions to express the solution in
		\State \(\boldsymbol{\varphi}\): basis functions of the NGO
		\For{\(b = 1, \dots, B\)}
		\State Generate a function \(u_b\) as the basis functions \(\psi_{ij}\) times random coefficients.
		\State Sample coefficients of PDE parameters \(\theta_b\)
		\State Compute NGO input vectors:
		\begin{subequations}
			\begin{align}
				\label{eq:assemble-theta}
				\boldsymbol\Theta_{b,ij}
				&= \int_{[0, 1]^2} \varphi_{ij}(\vec{x})\,\theta_b(\vec{x}) \, d\vec{x}, \\
				\label{eq:assemble-f}
				\mat{F}_{b,ij}
				&= \int_{[0, 1]^2} \varphi_{ij}(\vec{x})\,\mathcal{L}_{\theta_b}u_b(\vec{x}) \, d\vec{x}
				+ \int_{\partial[0, 1]^2} \hat{\mathcal{B}}_{\theta_b}\varphi_{ij}(\vec{x}) \, \mathcal{B}_{\theta_b}u_b(\vec{x}) \, d\vec{x}.
			\end{align}
		\end{subequations}
		\State Compute projection of \(u_b\) onto the NGO basis:
		\begin{align}
			\label{eq:assemble-u}
			\mat{U}_{b,ij} = \sum_{k,l=1}^{m} \mat{G}^{-1}_{ij,kl} \int_{[0, 1]^2} \varphi_{kl}(\vec{x}) \, u_b(\vec{x}) \, d\vec{x}.
		\end{align}
		\EndFor
		\Return \(\boldsymbol\Theta, \mat{F}, \mat{U}\)
		\EndFunction
	\end{algorithmic}
\end{algorithm}

\subsubsection{Fourier series}
To generate the training data, the PDE solutions \(u\) and coefficients \(\theta\) are generated as linear combinations of some function basis \(\psi_{ij}\). This function basis should satisfy a number of properties. First, we should be able to control the spectral contents of the generated functions, as this was found to be important in obtaining effective preconditioners in \cite{melchers2026when}. Second, the basis should be smooth and easy to differentiate, so that the computation of \(\mathcal{L}_\theta u\) and \(\mathcal{B}_\theta u\) can be done.

In this work, we choose to generate \(u\) and \(\theta\) using Fourier modes. For this, take some \emph{maximum frequency} \(K \in \N\), a \emph{domain length} \(L > 0\), and define the following set of wave numbers:
\begin{align}
	\Xi = \left\{ \frac{2\pi}{L}\vec{m}~|~\vec{m} \in [-K, -K+1, \dots, K-1, K]^d \right\}.
\end{align}
Then, we can define a \emph{periodic, complex-valued} function \(u: (0, L)^d \to \C\) in terms of complex exponentials, with complex-valued coefficients:
\begin{align}
	u(\vec{x}) = \sum_{\boldsymbol\xi \in \Xi} \hat{u}_{\boldsymbol\xi} \exp\left(i \, \boldsymbol\xi \cdot \vec{x} \right) \text{ where } \hat{u}_{\boldsymbol{\xi}} \in \C.
\end{align}
To ensure that \(u(\vec{x}) \in \R\) for all \(\vec{x}\), we require that the coefficients come in complex-conjugate pairs, i.e.~\(\hat{u}_{-\boldsymbol{\xi} } = \overline{\hat{u}_{\boldsymbol{\xi}} }\). In particular this means that \(\Im(\hat{u}_{\vec{0}}) = 0\). The resulting function \(u\) is real-valued and periodic on \([0, L]^d\). If we take \(L > 1\), then the restriction of \(u\) to \([0, 1]^d\) is a smooth, real-valued, and non-periodic function.

Furthermore, standard differential operators on \(u\) are easy to compute:
\begin{align*}
	\partial_1 u(\vec{x})
	 & = \sum_{\boldsymbol{\xi}}i\,\xi_1\,\hat{u}_{\boldsymbol{\xi} }\,\exp\left( i\,\boldsymbol{\xi} \cdot\vec{x} \right), \\
	\partial_2 u(\vec{x})
	 & = \sum_{\boldsymbol{\xi}}i\,\xi_2\,\hat{u}_{\boldsymbol{\xi} }\,\exp\left( i\,\boldsymbol{\xi} \cdot\vec{x} \right), \\
	\Delta u(\vec{x})
	 & = -\sum_{\boldsymbol{\xi}}\Vert \boldsymbol{\xi}  \Vert^2 \hat{u}_{\boldsymbol{\xi} }\,\exp\left( i\,\boldsymbol{\xi} \cdot\vec{x} \right).
\end{align*}

In previous work, the spectral content of the training data was found to have an effect on the effectiveness of the trained preconditioners. When generating manufactured solutions using Fourier modes, we control the spectral content of the solution by generating the coefficients randomly with different amplitudes:
\begin{align}
	\hat{u}_{\boldsymbol\xi} \sim \mathcal{N}(0, \sigma_{\boldsymbol\xi}^2) \text{ where } \sigma_{\boldsymbol\xi} = \frac{1}{1 + \ell^2\Vert \boldsymbol\xi \Vert^2}.
\end{align}
This way, the value of \(\ell > 0\), which can be interpreted as a length scale, can be used to change the spectral content of the randomly generated functions. Note that regardless of the value of \(\ell\), the functions will be in \(C^\infty\).

\subsubsection{Tensorised assembly}
An important property of the Fourier representation above is that it corresponds to a tensorised basis. In 2D, for example, the basis functions can be expressed as follows:
\begin{align*}
	\exp(i\,\boldsymbol{\xi} \cdot\vec{x})
	 & = \exp(i(\xi_1x + \xi_2y))
	= \exp(i\,\xi_1\,x)\,\exp(i\,\xi_2\,y).
\end{align*}
In the NGO, we also use a tensorised basis \(\varphi_{jk}(\vec{x}) = \varphi_j(x)\,\varphi_k(y)\), which allows us to express integrals of Fourier functions and such basis functions in tensorised form:
\begin{align*}
	 & \phantom{=} \int_{(0,1)^2} \varphi_{jk}(\vec{x})\,f(\vec{x})\,d\vec{x} \\
	 & = \int_{(0,1)^2} \varphi_{jk}(\vec{x})\,\Bigg( \sum_{\boldsymbol{\xi}} \hat{f}_{\boldsymbol{\xi} } \exp(i\,\boldsymbol{\xi} \cdot\vec{x}) \Bigg)\,d\vec{x} \\
	 & = \sum_{\boldsymbol{\xi}} \hat{f}_{\boldsymbol{\xi}} \int_0^1 \int_0^1 \left[ \varphi_{jk}(\vec{x})\,\exp(i\,\boldsymbol{\xi} \cdot\vec{x}) \right] dy\,dx \\
	 & = \sum_{\boldsymbol{\xi}} \hat{f}_{\boldsymbol{\xi}} \int_0^1 \int_0^1 \left[ \varphi_j(x)\,\varphi_k(y)\,\exp(i\,\xi_1\,x)\,\exp(i\,\xi_2\,y) \right] dy\,dx \\
	 & = \sum_{\boldsymbol{\xi}} \hat{f}_{\boldsymbol{\xi}} \left[ \int_0^1 \varphi_j(x)\,\exp(i\,\xi_1\,x)\,dx \right] \left[ \int_0^1 \varphi_k(y)\,\exp(i\,\xi_2\,y)\,dy \right].
\end{align*}
Therefore, if we pre-compute the inner products
\begin{align*}
	\mat{N}_{j\xi} = \int_0^1 \varphi_j(x)\,\exp(i\,\xi\,x)\,dx
\end{align*}
for all basis functions \(\varphi_j\) and frequencies \(\xi\), we can write this as:
\begin{align*}
	\int_{(0,1)^2} \varphi_{jk}(\vec{x})\,f(\vec{x})\,d\vec{x}
	 & = \sum_{\xi_1, \xi_2} \hat{f}_{(\xi_1, \xi_2)}\,\mat{N}_{j\xi_1}\,\mat{N}_{k\xi_2}.
\end{align*}
This allows for much faster assembly of the arrays \(\boldsymbol\Theta\) and \(\mat{F}\) in \cref{eq:assemble-theta,eq:assemble-f}. For the computation of \(\mat{U}\) in \cref{eq:assemble-u}, we can perform the projection using a series of 1D operations by additionally defining the one-dimensional Gram matrix:
\begin{align*}
	\mat{G}_{jk} &= \int_0^1 \varphi_j(x)\,\varphi_k(x)\,dx,
\end{align*}
and then the one-dimensional projection matrix
\begin{align*}
	\mat{P} &= \mat{G}^{-1}\,\mat{N},
\end{align*}
we can compute the projection of the true solution \(u(\vec{x})\) onto the tensor product B-spline basis as follows:
\begin{align*}
	\mat{U}_{b,jk} = \sum_{\xi_1,\xi_2}u_{(\xi_1, \xi_2)} \,\mat{P}_{j\xi_1}\,\mat{P}_{k\xi_2}.
\end{align*}

\FloatBarrier
\subsection{Preconditioning}
\label{sec:preconditioning}
Once an NGO is trained, we discretise and assemble linear PDEs and solve the resulting linear systems with various preconditioners. The discretisations are done using the finite element method, using FEniCS~\cite{baratta2023dolfinx}. For all tested equations, Dirichlet boundary conditions are imposed weakly (i.e.~using Nitsche's method~\cite{nitsche1971über}). The resulting linear systems are solved with Conjugate Gradients (CG~\cite{hestenes1952methods}) for systems that are symmetric and positive definite, and with Generalised Minimal Residual (GMRES~\cite{saad1986gmres}) for other systems.

As in earlier work, the neural operator output is used as a coarse correction and combined with a smoother \(\mat{M}^{-1}\) using \cref{eq:adef1}. To construct the (exact or learned) coarse correction in \cref{eq:coarse-correction}, the matrix \(\mat{Z}\) must also be defined. This matrix should map a vector in \(\R^m\), representing a function in the \(m\)-dimensional coarse space, to (an approximation of) the same function in the \(N\)-dimensional finite element space. Since we use Lagrange elements in our finite element discretisations, this process is naturally done using interpolation.

\begin{remark}
	When training the neural operators, all computations are done in single precision (32-bit). However, when used as a preconditioner, all operations, including the neural operator, are performed in double precision (64-bit). Of course, a reduction in computational cost can be achieved by performing some computations in single precision. However, we do not consider such mixed-precision approaches here, as the aim is to study the effect of the machine-learning-based preconditioners. For an overview of mixed-precision linear algebra in Krylov methods, we refer to Higham and Mary~\cite{higham2022mixed} and Abdelfattah \etal\cite{abdelfattah2021survey}.
\end{remark}

\section{Results}
\FloatBarrier
\subsection{Diffusion}
\label{sec:diffusion}
To begin, we will use a simple non-parametric diffusion equation with a fully linear U-Net as in \cref{fig:linear-unet}. The equation is as follows:
\begin{align}
	-\Delta u & = f \text{ on } \Omega = (0, 1)^d, \quad u = g \text{ on } \partial\Omega.
	\label{eq:diffusion-strong-form}
\end{align}
Here, \(d \in \{2, 3\}\) is the dimension of the domain. The dependence of the solution \(u\) on the source term \(f\) and boundary term \(g\) is characterised by the Green's function \(G\):
\begin{align*}
	u(\vec{x})
	 & = \int_\Omega G(\vec{x}, \vec{y})\,f(\vec{y})\,d\vec{y} - \int_{\partial\Omega} \vec{n} \cdot \nabla G(\vec{x}, \vec{y})\,g(\vec{y})\,d\vec{y}.
\end{align*}
Based on this formulation, we can generate the training data \cref{alg:datagen}. We discretise \cref{eq:diffusion-strong-form} using the Finite Element Method with quadrilateral elements, using Nitsche's method for imposition of Dirichlet boundary conditions:
\begin{align}
	\label{eq:diffusion-weak-form}
	\int_\Omega \nabla v \cdot \nabla u \, d\vec{x} + \int_\Gamma -\nabla v \cdot \vec{n}\,u - v \, \nabla u \cdot \vec{n} + \frac{C_s}{h} \, u \, v \, d\vec{x}
	 & =
	\int_\Omega v \, f \, d\vec{x} + \int_\Gamma - \nabla v \cdot \vec{n} \, g + \frac{C_s}{h} \, v \, g \, d\vec{x},
\end{align}
where \(C_s = 2(p + 1)^d\) is the stabilisation constant used by Nitsche's method, with \(p\) the element degree and \(h\) the element size. For this equation, \(\mat{M}^{-1}\) is chosen to be a single Jacobi smoothing step.

\subsubsection{Basis (coarse space)}
\label{sec:coarse-space}
\begin{figure}
	\centering
	\includegraphics[width=0.45\textwidth]{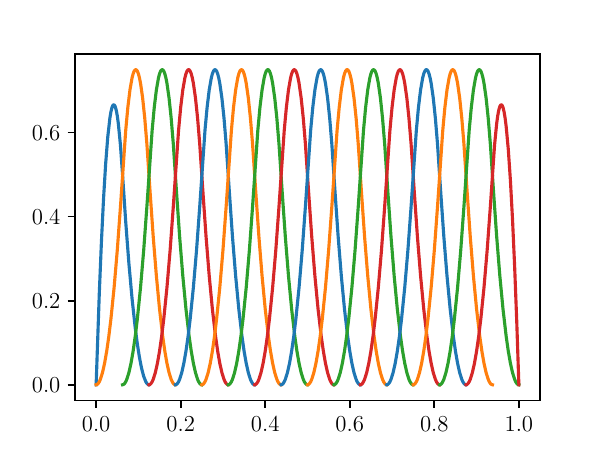}
	\caption{A visualisation of the B-spline basis functions used in one dimension. For clarity, a basis with 16 basis functions is shown here, but the models in this work use 32 basis functions per direction. In two and three dimensions, the basis consists of tensor products of this one-dimensional basis, leading to \(32^2 = 1024\) and \(32^3 = 32768\) basis functions, respectively.}
	\label{fig:basis1d}
\end{figure}

The coarse space is given by a tensor product of one-dimensional uniform cubic B-spline basis functions shown in \cref{fig:basis1d}. Note that compared to a B-spline basis with an open knot vector, this basis omits the first and last basis functions. This is in accordance with the finding in earlier work that basis functions supported on Dirichlet boundaries lead to poor preconditioners.

\subsubsection{Effect of linear-algebraic constraints}
\label{sec:diffusion-effect-of-constraints}
Since the finite element discretisation of \cref{eq:diffusion-strong-form} is SPD, it will be solved with conjugate gradients in which case the preconditioner should also be SPD. To test the effect of enforcing symmetry and/or positive-definiteness in the linear U-Net, we first train different U-Nets with various constraints and evaluate their effectiveness as preconditioner.

\begin{table}
	\centering
	\caption{Number of CG iterations required to solve \cref{eq:diffusion-strong-form} with various exact and NGO-based preconditioners. Results are reported for bilinear and biquadratic elements, and for five different mesh sizes.}
	\label{tab:diffusion-effect-of-spd}
	\begin{tabular}{l  r  rrrrr  rrrrr}
		\toprule
		\multirow{3}*{Model} & \multirow{3}*{Params} & \multicolumn{10}{c}{CG Iters} \\
		&& \multicolumn{5}{c}{Bilinears} & \multicolumn{5}{c}{Biquadratics} \\
		&& 32 & 64 & 128 & 256 & 512 & 32 & 64 & 128 & 256 & 512 \\
		\midrule
		Exact \(\mat{E}\)    & -
		& 11 & 10 & 17 & 34 & 70  & 10 & 10 & 20 & 43 & 87  \\
		Linear               & 55360
		& 11 & 12 & 22 & 43 & 110 & 14 & 16 & 34 & 60 & 171 \\
		Symmetric            & 37920
		& 11 & 12 & 21 & 39 & 74  & 13 & 17 & 39 & 68 & 120 \\
		PD                   & 58400
		& 12 & 13 & 23 & 45 & 97  & 15 & 15 & 32 & 59 & 131 \\
		SPD                  & 27680
		& 11 & 12 & 21 & 40 & 75  & 13 & 15 & 29 & 50 & 92  \\
		\bottomrule
	\end{tabular}
\end{table}

\Cref{tab:diffusion-effect-of-spd} shows the average number of CG iterations for various preconditioners, mesh sizes, and element degrees. This table shows that the SPD U-Net usually performs as well as, or slightly better than, U-Nets with fewer constraints enforced. Furthermore, the symmetric and SPD U-Nets have significantly fewer trainable parameters than the other two U-Nets, which is found to result in slightly faster training and lower memory usage. As such, SPD U-Nets will be used for preconditioning diffusion problems from here on.

\subsubsection{Effect of hidden layer size}
The previous set of results was obtained by training U-Nets with \(C = 32\) hidden channels in the convolutional layers. Increasing this parameter is expected to increase the computational cost of the model, but also to reduce the number of CG iterations. As such, the number of hidden channels in the U-Net should be chosen to strike a balance between fast convergence of CG and computationally efficient application.

\Cref{tab:diff2d-cg-iters-vs-channels} shows how the number of CG iterations depends on the number of hidden channels \(C\). In general, increasing \(C\) indeed results in a decrease in the CG iteration count, although the effect is not very large. The larger the number of hidden channels, the more closely the NGO iteration count approaches that of the exact coarse solves.

\Cref{tab:diff2d-cg-time-vs-channels} shows the \emph{time taken} to solve the equations, rather than the number of CG iterations. The effect of \(C\) on the solve time is less clear than the effect on iteration counts: which NGO produces the fastest solves depends non-monotonically on the discretisation. Note that these times include the time taken to construct the preconditioner.

\begin{figure}
	\centering
	\includegraphics[width=0.45\textwidth]{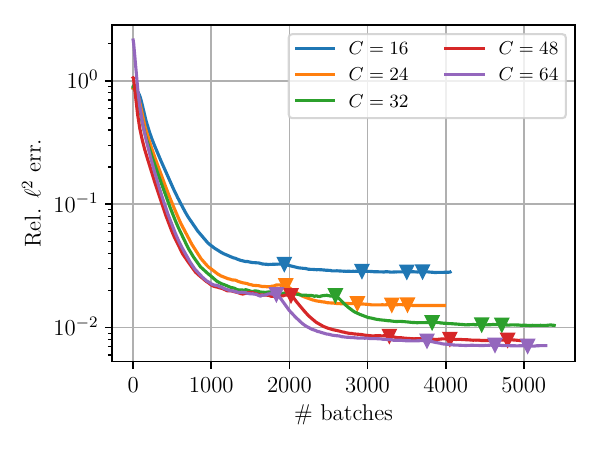}
	\caption{Training convergence of linear U-Nets on 2D diffusion problems. The triangle markers indicate points at which the learning rate is decreased. Note that these convergence curves are smoothed with an exponential moving average (EMA) loss.}
	\label{fig:diff2d-conv}
\end{figure}

\begin{table}
	\centering
	\caption{The number of CG iterations required to solve discretisations of the diffusion equation for various mesh sizes and element degrees, using NGO preconditioners with varying channel count \(C\).}
	\label{tab:diff2d-cg-iters-vs-channels}
	\begin{tabular}{l  r  rrrrr  rrrrr}
		\toprule
		\multirow{3}*{Model} & \multirow{3}*{Params} & \multicolumn{10}{c}{CG Iters} \\
		&& \multicolumn{5}{c}{Bilinears} & \multicolumn{5}{c}{Biquadratics} \\
		&& 32 & 64 & 128 & 256 & 512 & 32 & 64 & 128 & 256 & 512 \\
		\midrule
		Exact \(\mat{E}\) & -
		& 11 & 10 & 17 & 34 & 70   &   10 & 10 & 20 & 43 &  87 \\
		\(C = 16\)        & 6928
		& 15 & 16 & 24 & 44 & 83   &   20 & 21 & 33 & 55 & 102 \\
		\(C = 24\)        & 15576
		& 12 & 14 & 22 & 41 & 76   &   15 & 20 & 35 & 59 &  95 \\
		\(C = 32\)        & 27680
		& 11 & 12 & 21 & 40 & 75   &   13 & 15 & 29 & 50 &  92 \\
		\(C = 48\)        & 62256
		& 11 & 11 & 20 & 38 & 72   &   12 & 14 & 29 & 52 &  91 \\
		\(C = 64\)        & 110656
		& 11 & 11 & 20 & 37 & 72   &   11 & 13 & 28 & 50 &  90 \\
		\bottomrule
	\end{tabular}
\end{table}

\begin{table}
	\caption{The total solve time for discretisations of the diffusion equation.}
	\label{tab:diff2d-cg-time-vs-channels}
	\begin{tabular}{l  r  rrrrr  rrrrr}
		\toprule
		\multirow{3}*{Model} & \multirow{3}*{Params} & \multicolumn{10}{c}{Total solve time [ms]} \\
		&& \multicolumn{5}{c}{Bilinears} & \multicolumn{5}{c}{Biquadratics} \\
        && 32  & 64   & 128  & 256   & 512     & 32     & 64   & 128  & 256   & 512 \\
		\midrule
		Exact \(\mat{E}\)    & -
		& 16.5 & 21.6 & 33.4 & 135.1 & 987.8   &   14.8 & 21.7 & 38.4 & 211.7 & 1512.6 \\
		\(C = 16\)           & 6928
		& 12.1 & 14.2 & 27.1 & 96.3  & 768.7   &   16.5 & 20.0 & 43.1 & 184.3 & 1382.7 \\
		\(C = 24\)           & 15576
		& 11.4 & 15.7 & 27.7 & 98.2  & 727.1   &   14.6 & 21.0 & 49.3 & 200.0 & 1451.8 \\
		\(C = 32\)           & 27680
		& 13.5 & 15.3 & 28.6 & 101.1 & 718.9   &   14.6 & 19.0 & 46.8 & 195.0 & 1242.8 \\
		\(C = 48\)           & 62256
		& 16.6 & 18.7 & 35.9 & 118.6 & 747.1   &   18.7 & 22.7 & 58.9 & 222.9 & 1303.4 \\
		\(C = 64\)           & 110656
		& 23.5 & 23.8 & 46.9 & 136.2 & 795.0   &   23.0 & 29.9 & 80.4 & 253.5 & 1355.1 \\
		\bottomrule
	\end{tabular}
\end{table}

\subsubsection{Effect of training procedure}
\label{sec:diff-effect-of-training}
The NGOs are trained using the procedure described in \cref{sec:training} with data generated using \cref{alg:datagen}, and although this training method appears to produce good preconditioners, an alternative training strategy could be to train the NGO to approximate the coarse solution operator \(\mat{E}^{-1}\). As exact coarse solves are found to result in lower CG iteration counts than the NGO-based coarse corrections, training the NGO to approximate \(\mat{E}^{-1}\) directly may lead to more effective preconditioners.

To study the effect of the training strategy, we train an additional NGO to map random vectors \(\vec{x}\) to the corresponding coarse solution \(\vec{y} = \mat{E}^{-1}\vec{x}\). As in \cref{alg:training}, random batches of vectors \(\vec{x}, \vec{y}\) are generated during training, i.e.~we do not precompute a fixed-size dataset.

\Cref{tab:diff-ngo-Einv} shows the effect that the training strategy has on the resulting preconditioner. This effect is seen to be minor, as the two NGOs perform similarly on all discretisations.
\begin{table}
	\caption{CG iterations required to solve 2D diffusion problems where the coarse correction is done (i) exactly, (ii) with an NGO trained using \cref{alg:datagen}, or (iii) an NGO trained to approximate \(\mat{E}^{-1}\).}
	\label{tab:diff-ngo-Einv}
	\begin{tabular}{l rrrrr rrrrr}
		\toprule
		\multirow{3}*{Model} & \multicolumn{10}{c}{CG Iters} \\
		& \multicolumn{5}{c}{Bilinears} & \multicolumn{5}{c}{Biquadratics} \\
		& 32 & 64 & 128 & 256 & 512 & 32 & 64 & 128 & 256 & 512 \\
		\midrule
		A-DEF1 exact
		& 11 & 10 &  17 &  34 &  70 & 10 &  10 &  20 &  43 &  87 \\
		A-DEF1 NGO
		& 11 & 11 &  20 &  38 &  72 & 12 &  14 &  29 &  52 &  91 \\
		A-DEF1 NGO, trained on \(\mat{E}^{-1}\)
		& 11 & 11 &  20 &  38 &  73 & 14 &  15 &  28 &  47 &  91 \\
		\bottomrule
	\end{tabular}
\end{table}

\subsubsection{Comparison to reference methods}
\begin{figure}
	\centering
	\begin{subfigure}{0.45\textwidth}
		\includegraphics[width=\textwidth]{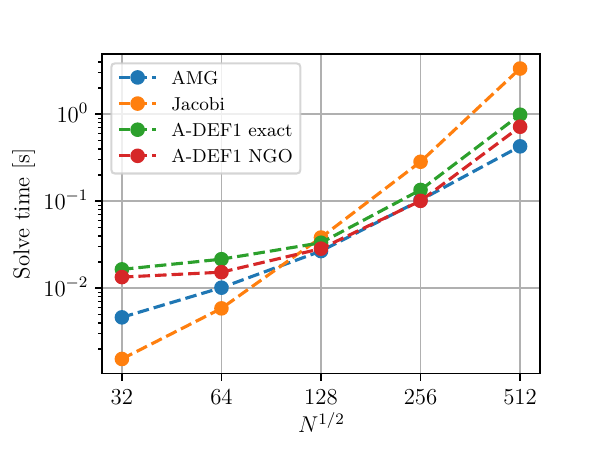}
		\caption{Bilinear elements}
	\end{subfigure}
	\begin{subfigure}{0.45\textwidth}
		\includegraphics[width=\textwidth]{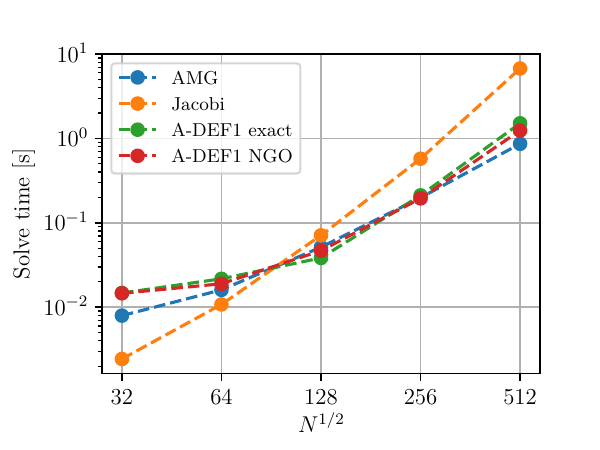}
		\caption{Biquadratic elements}
	\end{subfigure}
	\caption{Total solve time as function of mesh size and preconditioner. Note that for biquadratic elements, the number of elements is halved in each dimension so as to keep the total number of degrees of freedom the same as in the corresponding bilinear case.}
	\label{fig:diff2d-performance-cpu}
\end{figure}

\Cref{fig:diff2d-performance-cpu} shows the performance comparison to Algebraic Multigrid (AMG\footnote{For 2D problems, we use the classical AMG approach of Ruge and Stüben~\cite{ruge1987algebraic}, while for 3D problems the Smoothed Aggregation (SA) variant of Vaněk \etal\cite{vaněk1996algebraic} was used.}), Jacobi iteration, and exact two-level preconditioning. The main conclusions are as follows:
\begin{itemize}
	\item Jacobi iteration is the fastest for very coarse meshes, but suffers from poor scaling resulting in uncompetitive performance on finer meshes.
	\item Two-level preconditioning with NGOs is roughly as fast as exact two-level preconditioning.
	\item However, AMG is the obvious choice here as it is always either faster, or approximately as fast, as any of the other preconditioners.
\end{itemize}
\Cref{fig:diff2d-performance-cpu} also explains the small effect of the training procedure investigated above: when trained using manufactured solutions, the NGO already approximates the exact coarse solves very well. Therefore, training the NGO specifically to approximate \(\mat{E}^{-1}\) does not meaningfully improve the preconditioner.

\begin{remark}
	Since training the NGO on \(\mat{E}^{-1}\) directly performs as well as the manufactured solutions training method, this may appear to be an appealing training strategy. However, for the other equations considered in this work, training on \(\mat{E}^{-1}\) would be computationally much more expensive. In an advection-diffusion equation, or other parametrised PDE, the matrix \(\mat{E}\) is not fixed, but depends on the (randomly generated) parameters \(\theta\). As such, generating a single training sample \(\theta, \vec{x}, \vec{y}\) where \(\mat{E}_\theta\vec{y} = \vec{x}\) requires assembling the coarse system \(\mat{E}_\theta\). This is a computationally expensive step, and one that has to be performed \(B = 100\) times for each batch of problems that is generated. Based on the experiments done in this work, the assembly time would dominate the computational cost of the training loop.
\end{remark}

\subsubsection{Solving on GPUs}
\begin{figure}
	\centering
	\begin{subfigure}{0.45\textwidth}
		\includegraphics[width=\textwidth]{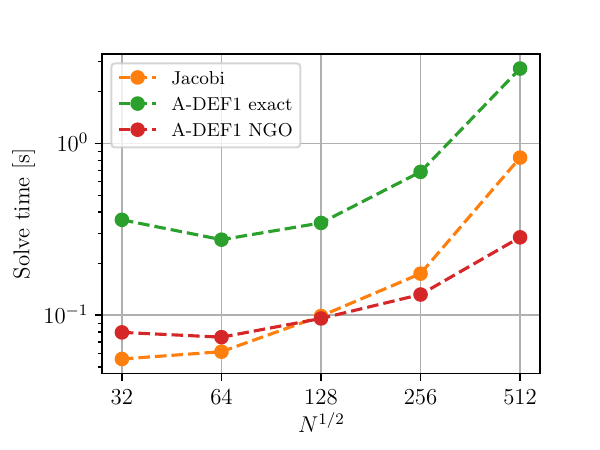}
		\caption{Bilinear elements}
	\end{subfigure}
	\begin{subfigure}{0.45\textwidth}
		\includegraphics[width=\textwidth]{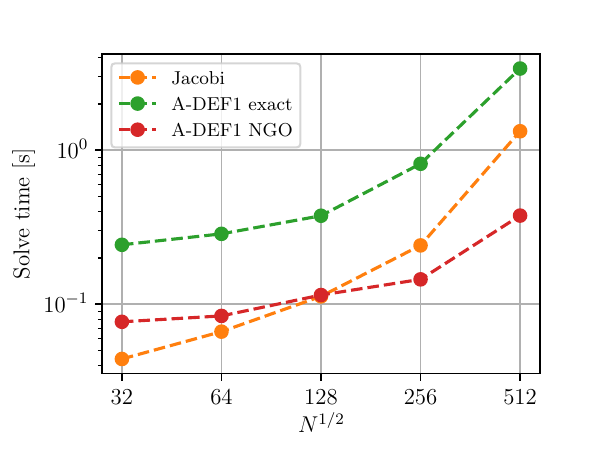}
		\caption{Biquadratic elements}
	\end{subfigure}
	\caption{Total solve time as function of mesh size and preconditioner when running on a GPU. Note that for biquadratic elements, the number of elements is halved in each dimension so as to keep the total number of degrees of freedom the same as in the corresponding bilinear case. AMG preconditioners are omitted from these plots as PyAMG does not support running on GPUs.}
	\label{fig:diff2d-performance-gpu}
\end{figure}

A potential advantage of NGOs is that since they consist only of dense and parallelisable operations, they may allow for computationally more efficient evaluation on GPUs, when compared to e.g.~the sparse direct solves required by exact two-level preconditioning. \Cref{fig:diff2d-performance-gpu} shows the same data as \cref{fig:diff2d-performance-cpu}, but this time on a GPU. This shows that the NGO-based coarse correction is now much faster than exact coarse solves. In particular, the exact two-level preconditioners suffer from very slow solves on coarse meshes, which is due to the expensive factorisation step of the coarse matrix \(\mat{E}\).

\begin{remark}
	In these tests, the assembly of both the full-order and coarse matrices is accelerated by making use of their Kronecker structure (see \cref{app:tensorised-assembly}). In particular, this means that the assembly of the coarse system in the exact two-level preconditioning case is expected to be much slower in the general case where such Kronecker structure does not exist.
\end{remark}

\subsubsection{3D Diffusion}
\begin{figure}
	\centering
	\begin{subfigure}{0.45\textwidth}
		\includegraphics[width=\textwidth]{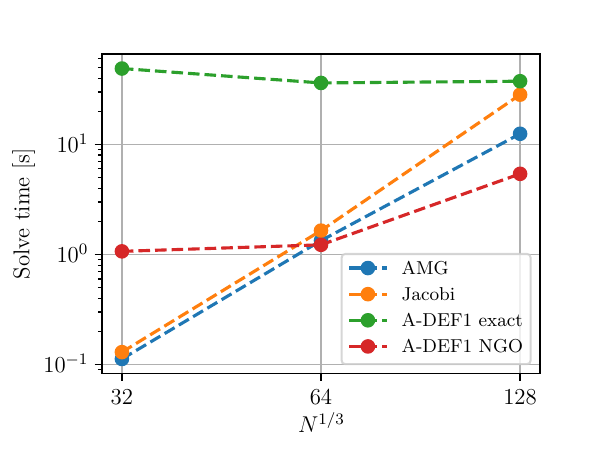}
		\caption{CPU, trilinear elements}
	\end{subfigure}
	\begin{subfigure}{0.45\textwidth}
		\includegraphics[width=\textwidth]{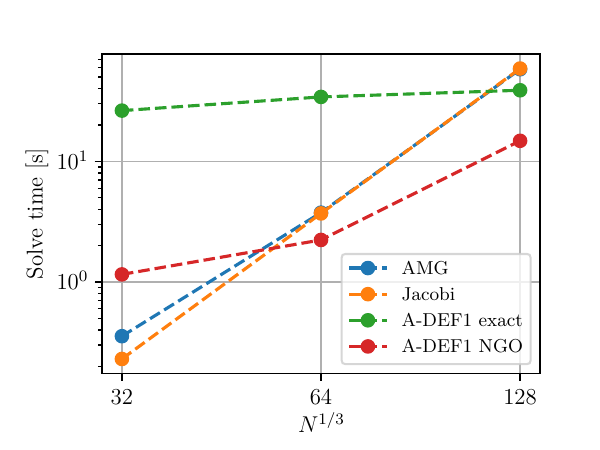}
		\caption{CPU, triquadratic elements}
		\label{subfig:diff3d-perf-cpu-biquad}
	\end{subfigure} \\
	\begin{subfigure}{0.45\textwidth}
		\includegraphics[width=\textwidth]{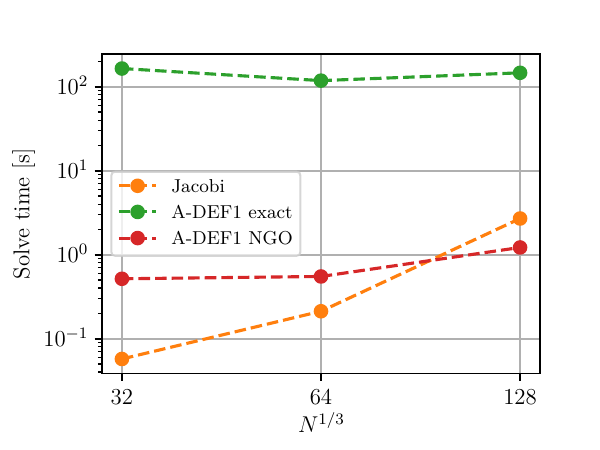}
		\caption{GPU, trilinear elements}
	\end{subfigure}
	\begin{subfigure}{0.45\textwidth}
		\includegraphics[width=\textwidth]{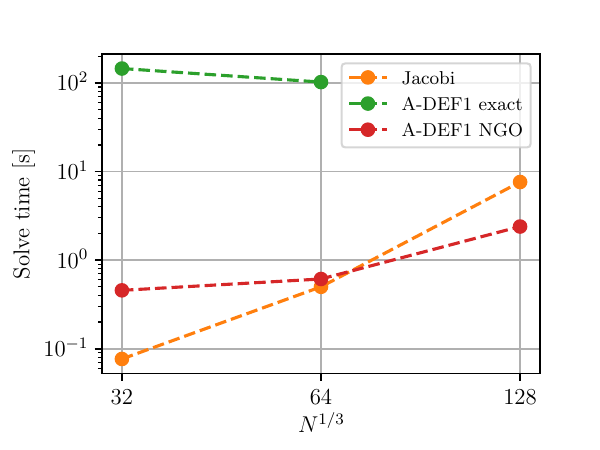}
		\caption{GPU, triquadratic elements}
	\end{subfigure}
	\caption{Total solve time as function of mesh size and preconditioner when solving 3D diffusion problems. The GPU plots omit the AMG preconditioner as PyAMG does not support running on GPUs.}
	\label{fig:diff3d-performance}
\end{figure}

\Cref{fig:diff3d-performance} shows the time taken to solve three-dimensional diffusion equations on various meshes with various preconditioners. These results indicate that on GPUs, the sparse factorisation and sparse solves required by exact two-level preconditioning are computationally even more demanding, resulting in far slower solves than AMG, Jacobi, and NGO-based coarse corrections. There are two likely reasons for this: first, the tensorised coarse space now has dimension \(32^3 = 32768\), which is \(32\) times larger than the \(32^2 = 1024\)-dimensional coarse space in the two-dimensional case, resulting in a larger coarse matrix \(\mat{E}\). Second, discretisations of three-dimensional PDEs result in matrices with a higher bandwidth and more non-zeros per row than in the two-dimensional case. These factors all contribute to increased computational cost of the factorisation of the coarse matrix \(\mat{E}\) and the subsequent sparse direct solves.

To further illustrate the performance comparison of the different preconditioners, \cref{tab:diff3d-time-breakdown} splits the total solve time up into the time taken to construct the preconditioner and to solve the linear system. This breakdown is shown for the \(128 \times 128 \times 128\) triquadratic case on the CPU (i.e. as in \cref{subfig:diff3d-perf-cpu-biquad}), as this is a case where the total solve time is similar for each preconditioner. \Cref{tab:diff3d-time-breakdown} shows the following:
\begin{itemize}
	\item AMG converges in the fewest number of iterations, but is still slow due to the relatively large time per iteration and high setup time.
	\item Jacobi iteration converges in a similar amount of time, but for completely different reasons: the setup is now very fast, and each CG iteration is fast which compensates for the large number of iterations required.
	\item Exact two-level preconditioning suffers from a high setup cost like AMG, but is much cheaper per CG iteration while requiring only a few more iterations than AMG. The result is that exact two-level preconditioning is faster overall than AMG.
	\item NGO-based two-level preconditioning is much faster in the setup phase than exact two-level preconditioning, due to the elimination of the sparse factorisation. However, this comes at the cost of a larger iteration count, as well as slightly slower iterations.
\end{itemize}
The end result is that NGO-based two-level preconditioning is by far the fastest method overall, but not the fastest when measuring the solve time only. This is an important limitation: in cases such as unsteady PDEs, where a large number of linear systems is solved with the same matrix but different right-hand-side vectors, the setup is only done once while the linear solves are done many times. Then, the total time taken can be stated to be \(t_{\text{setup}} + N_s \, t_{\text{solve}}\), where \(N_s > 1\) is the number of linear solves (e.g.~the number of time steps in an unsteady PDE). Using the setup and solve times of \cref{tab:diff3d-time-breakdown}, we find that exact two-level preconditioning is actually the fastest method when \(N_s \geq 6\), as the increased setup time is compensated for by faster linear solves.

\begin{table}
	\centering
	\caption{Breakdown of the time taken to solve the 3D diffusion problem on a CPU, discretised on a \(128 \times 128 \times 128\) triquadratic mesh.}
	\label{tab:diff3d-time-breakdown}
	\begin{tabular}{lrrrr}
		\toprule
		\multirow{2}*{Preconditioner} & \multirow{2}*{CG iters} & \multicolumn{3}{c}{Time taken [s]}                 \\
		                              &                         & Setup                              & Solve & Total \\
		\midrule
		AMG                           & 19                      & 35.19                              & 22.83 & 58.02 \\
		Jacobi                        & 242                     & 0.12                               & 58.71 & 58.82 \\
		A-DEF1 exact                  & 24                      & 29.42                              & 9.43  & 38.85 \\
		A-DEF1 NGO                    & 35                      & 0.12                               & 14.69 & 14.80 \\
		\bottomrule
	\end{tabular}
\end{table}

\FloatBarrier
\subsection{Advection-diffusion}
\label{sec:advection-diffusion}
The results of \cref{sec:diffusion} indicate that NGOs produce coarse corrections that are effective and relatively computationally efficient for diffusion problems. In this section, we consider the advection-diffusion equation, parametrised by the diffusivity \(\varepsilon\) and velocity field \(\vec{c}\):
\begin{align}
	-\varepsilon\Delta u + \vec{c}\cdot\nabla u & = f \text{ on } \Omega = (0, 1)^d, \quad u = g \text{ on } \partial\Omega.
	\label{eq:advdiff-strong-form}
\end{align}
Here, \(\vec{c}: \Omega \to \R^d\) is a divergence-free velocity field, and \(\varepsilon > 0\) is constant in space. However, the Péclet number \(\text{Pe} = \frac{\norm{\vec{c}}_\infty}{\varepsilon}\) can vary between problems, to study the behaviour of the various preconditioners in the diffusion-dominated, intermediate, and advection-dominated regimes.

\begin{figure}
	\centering
	\includegraphics[width=0.45\textwidth]{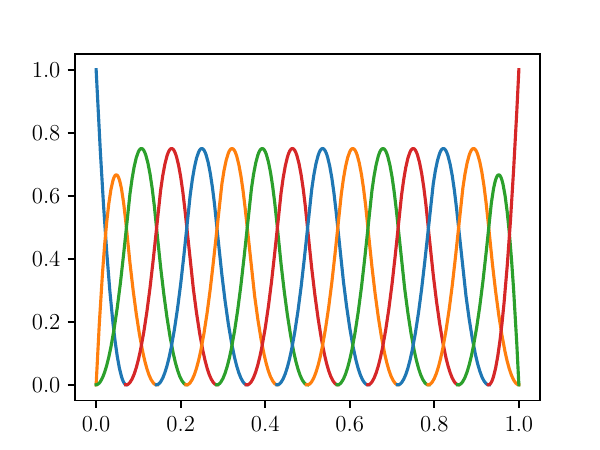}
	\caption{A one-dimensional B-spline basis which now includes functions supported on the boundary. Like \cref{fig:basis1d}, this figure shows 16 basis functions while the actual bases use \(32\) basis functions per dimension.}
	\label{fig:basis1d-withbcs}
\end{figure}

We discretise \cref{eq:advdiff-strong-form} using the weak form of Bazilevs and Hughes~\cite{bazilevs2005weak}:
\begin{multline*}
	\int_\Omega \nabla v \cdot (\varepsilon\nabla u - \vec{c} \, u) \, d\vec{x}
	+ \int_\Omega \tau \, (\vec{c} \cdot \nabla v) \, (-\varepsilon \Delta u + \vec{c} \cdot \nabla u) \, d\vec{x}
	+ \int_\Gamma v (-\varepsilon\nabla u\cdot\vec{n} + \vec{c}\cdot\vec{n} \, u) \, d\vec{x} \\
	+ \int_{\Gamma_{\text{in}}} (-\varepsilon \, \nabla v\cdot\vec{n} - \vec{c}\cdot\vec{n} \, v) \, u \, d\vec{x}
	+ \int_{\Gamma_{\text{out}}} -\varepsilon \, \nabla v\cdot\vec{n} \, u \, d\vec{x}
	+ \frac{C_s}{h} \int_\Gamma v \, \varepsilon \, u \, d\vec{x} \\
	= \int_\Omega v \, f \, d\vec{x}
	+ \int_\Omega \tau \, (\vec{c} \cdot \nabla v) \, f \, d\vec{x}
	+ \int_{\Gamma_{\text{in}}} (-\varepsilon\nabla v\cdot\vec{n} - \vec{c}\cdot\vec{n} \, v) \, g \, d\vec{x}
	+ \int_{\Gamma_{\text{out}}} -\varepsilon\nabla v\cdot\vec{n} \, g \, d\vec{x}
	+ \frac{C_s}{h} \int_\Gamma v \, g \, d\vec{x},
\end{multline*}
where \(\tau\) is the SUPG stabilisation parameter computed as in Bazilevs and Hughes~\cite{bazilevs2005weak} and \(C_s\) is the Nitsche stabilisation parameter \(C_s = 2(p + 1)^d\). The partial boundaries \(\Gamma_{\text{in}}\) and \(\Gamma_{\text{out}}\) are defined as the parts of the boundary \(\Gamma\) where \(\vec{c}\cdot\vec{n} < 0\) and \(\vec{c}\cdot\vec{n} \geq 0\), respectively. The Green's function formulation for the NGOs uses the unstabilised right-hand-side terms of this weak form:
\begin{align*}
	u(\vec{x})
	 & = \int_\Omega G(\vec{x}, \vec{y})\,f(\vec{y})\,d\vec{y} - \varepsilon \int_{\partial\Omega} \nabla G(\vec{x}, \vec{y})\,g(\vec{y})\,d\vec{y} - \int_{\partial\Omega} (\vec{c} \cdot \vec{n})_- G(\vec{x}, \vec{y}) \, g(\vec{y}) \, d\vec{y},
\end{align*}
where we define \((\vec{c}\cdot\vec{n})_- = \min(0, \vec{c} \cdot \vec{n})\). Unlike the diffusion case, the B-spline basis now includes basis functions supported on the boundary (see \cref{fig:basis1d-withbcs}). Without these basis functions, the last term in the above equation would vanish, and the Dirichlet boundary conditions would not enter the equation in the advective limit.

The NGO for advection-diffusion has the architecture of \cref{fig:semilinear-unet}, where \(\boldsymbol\theta\) consists of three channels:
\begin{align*}
	\boldsymbol\theta_{1ij} = \int_\Omega \varepsilon \, \varphi_{ij}(\vec{x}) \, d\vec{x},
	\quad
	\boldsymbol\theta_{2ij} = \int_\Omega \vec{c}_1(\vec{x}) \, \varphi_{ij}(\vec{x}) \, d\vec{x},
	\quad
	\boldsymbol\theta_{3ij} = \int_\Omega \vec{c}_2(\vec{x}) \, \varphi_{ij}(\vec{x}) \, d\vec{x}.
\end{align*}
The U-Net inputs \(\boldsymbol\theta\) and \(\vec{f}\) are then scaled to ensure \(\max_{c,i,j}|\boldsymbol\theta_{cij}| = 1\), which enforces scaling equivariance and ensures that the magnitudes of \(\boldsymbol\theta\) are in distribution.

Note that the qualitative behaviour of solutions to \cref{eq:advdiff-strong-form} as \(\text{Pe} \to \infty\) depends strongly on the velocity field. In particular, if there is some smooth subdomain \(\widehat{\Omega} \subset \Omega\) such that \(\vec{c} \perp \vec{n}_{\widehat{\Omega}}\) on \(\partial \widehat{\Omega}\), i.e.~if there is no inflow or outflow through \(\partial C\), then we find that
\begin{align*}
	\int_{\widehat{\Omega}} \vec{c} \cdot \nabla u \, d\vec{x}
	 & = \int_{\widehat{\Omega}} \nabla \cdot (\vec{c} \, u) \, d\vec{x}
	= \int_{\partial \widehat{\Omega}} u \, \vec{c} \cdot \vec{n} \, d\vec{x}
	= 0,
\end{align*}
which means that \cref{eq:advdiff-strong-form} is only well-posed in the advective limit (apart from boundary conditions) if \(\int_C f \, d\vec{x} = 0\). This means that to ensure that the NGO is only trained on well-posed problems, we must either (i) limit the maximum Péclet number used to construct manufactured solutions, or (ii) ensure that velocity fields for which such a subdomain \(\widehat{\Omega}\) exists are not used during training. To keep the process of generating velocity fields simple, we choose to limit the Péclet numbers.

\paragraph{Distribution of Péclet numbers}
The Péclet numbers are sampled as
\begin{align*}
	\text{Pe} \sim U(0, 10^3).
\end{align*}
The diffusion coefficient \(\varepsilon\) and velocity field \(\vec{c}\) are then chosen to satisfy
\begin{align*}
	\varepsilon = \frac{1}{\text{Pe} + 1}, \quad \norm{\vec{c}}_{L^\infty} = \frac{\text{Pe}}{\text{Pe} + 1},
\end{align*}
so that the ratio \(\frac{\norm{\vec{c}}_{L^\infty}}{\varepsilon}\) equals the prescribed Péclet number.

\paragraph{Distribution of velocity fields}
The velocity fields are generated in the Fourier domain, using the following steps:
\begin{enumerate}
	\item Generate independent random coefficients from a complex Gaussian distribution:
	      \begin{align*}
		      \vec{c}_{\boldsymbol\xi} \sim \mathcal{N}_{\C}\left(0, \mathcal{I}_{d \times d}\right) \text{ for } \boldsymbol\xi \in \left\{ \frac{2\pi}{L}\vec{m}~|~\vec{m} \in [-5, -4, \dots, 4, 5]^d \right\}.
	      \end{align*}
	\item Update the coefficients so that the velocity field is real-valued:
	      \begin{align*}
		      \vec{c}_{\boldsymbol\xi} \leftarrow \frac{1}{2}\left( \vec{c}_{\boldsymbol\xi} + \overline{\vec{c}_{-\boldsymbol\xi}} \right).
	      \end{align*}
	\item Update the coefficients so that the velocity field is divergence-free:
	      \begin{align}
			\label{eq:fourier-force-div0}
		      \vec{c}_{\boldsymbol\xi} \leftarrow \vec{c}_{\boldsymbol\xi} - \frac{\boldsymbol\xi \cdot \vec{c}_{\boldsymbol\xi}}{\Vert\boldsymbol\xi\Vert^2}\boldsymbol\xi \quad \text{for } \boldsymbol\xi \neq \vec{0}.
	      \end{align}
	\item Generate a random length scale \(\ell \sim U(0.1, 0.5)\) and scale the coefficients:
	      \begin{align*}
		      \vec{c}_{\boldsymbol\xi} \leftarrow \frac{1}{1 + \ell^2\Vert\boldsymbol\xi\Vert^2} \vec{c}_{\boldsymbol\xi}.
	      \end{align*}
	\item The velocity field is then given as
	\begin{align}
		\vec{c}(\vec{x}) = \sum_{\boldsymbol\xi \in \Xi} \vec{c}_{\boldsymbol\xi} \exp(i\,\boldsymbol\xi\cdot\vec{x}).
	\end{align}
\end{enumerate}
Enforcing the linear operator to be positive definite as in \cref{sec:sym-pd-unets} was not found to improve the effectiveness of the preconditioner. As such, the U-Nets in this section have no additional linear-algebraic properties enforced.

\subsubsection{2D results}
\begin{figure}
	\includegraphics[width=\textwidth]{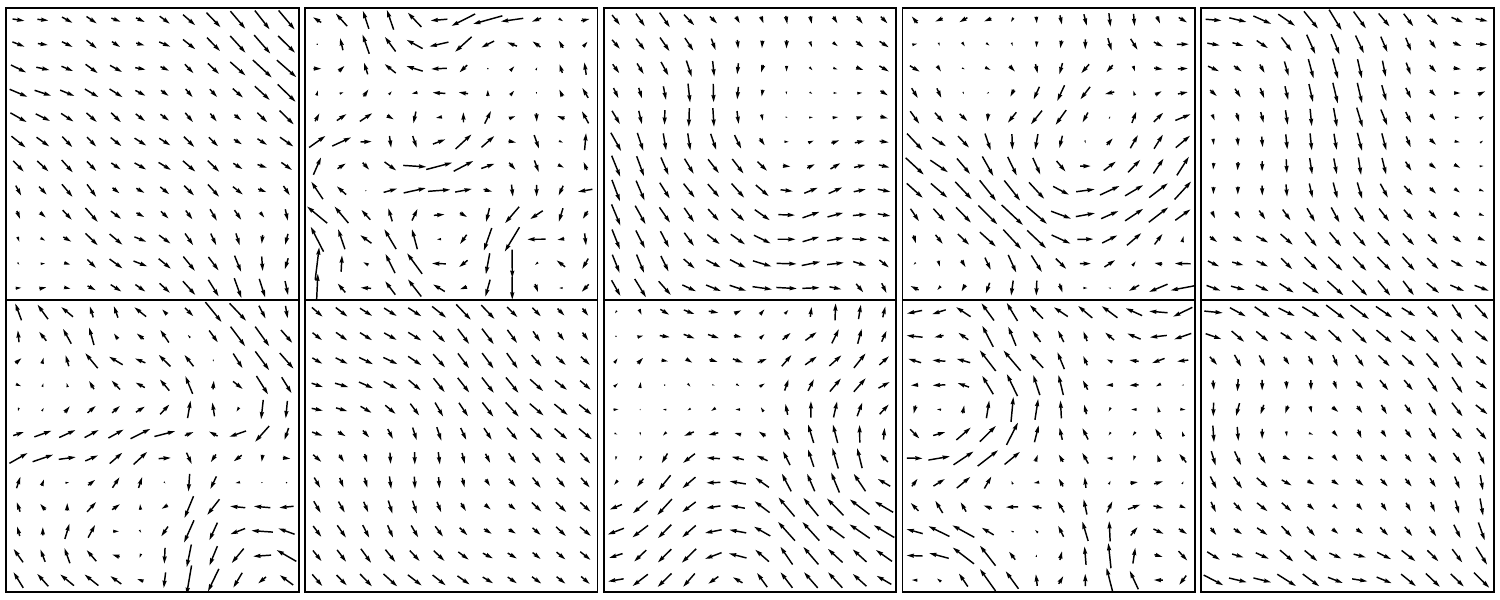}
	\caption{The 10 random velocity fields used to test the preconditioners}
	\label{fig:advdiff-2d-velocity-fields}
\end{figure}

\begin{figure}
	\includegraphics[width=0.45\textwidth]{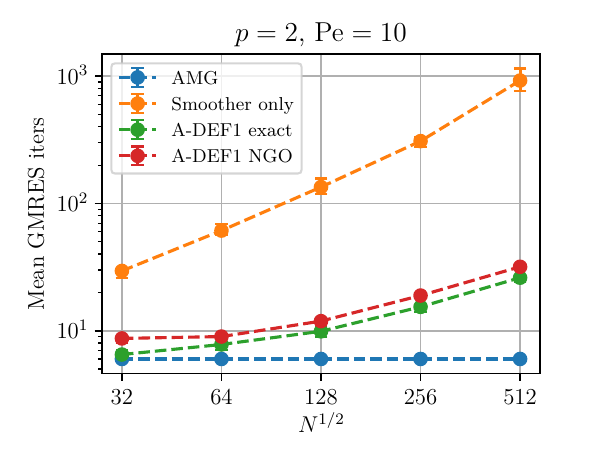}
	\includegraphics[width=0.45\textwidth]{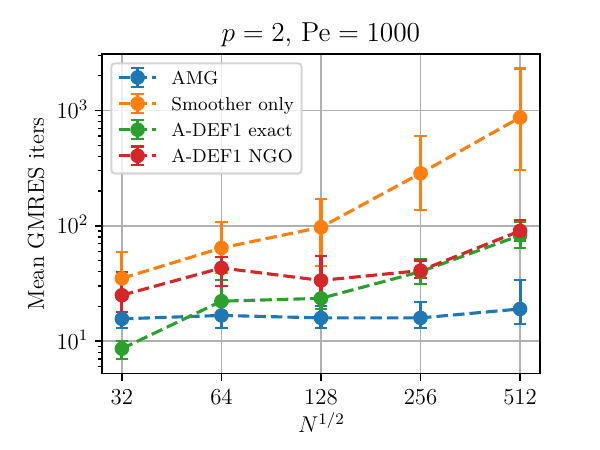} \\
	\includegraphics[width=0.45\textwidth]{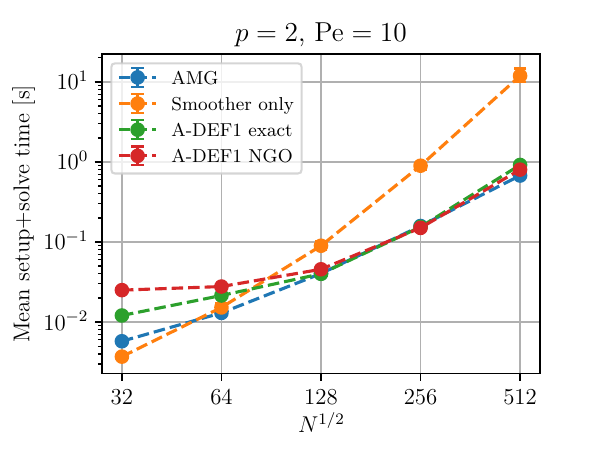}
	\includegraphics[width=0.45\textwidth]{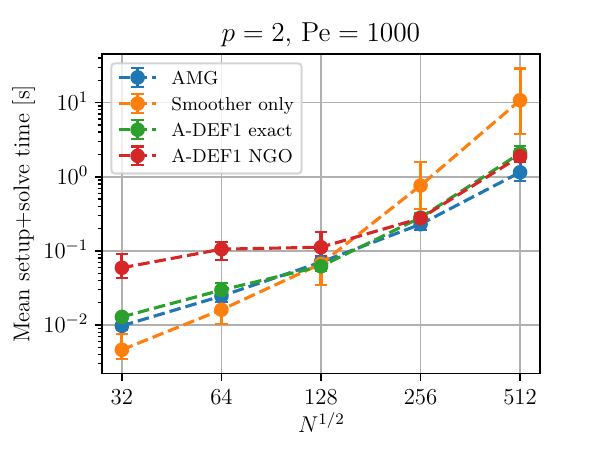}
	\caption{Mean GMRES iterations and time required for solving the advection-diffusion problems with velocity fields as in \cref{fig:advdiff-2d-velocity-fields}. Left: \(\text{Pe}=10\) (diffusion-dominated). Right: \(\text{Pe}=1000\) (advection-dominated). The dashed lines indicate the mean iteration counts over the 10 test problems, while error bars represent the minimum and maximum.}
	\label{fig:advdiff-2d-iters}
\end{figure}

\Cref{fig:advdiff-2d-velocity-fields} shows the 10 velocity fields used for testing. \Cref{fig:advdiff-2d-iters} shows a sample of the results (two different Péclet numbers, biquadratic elements). The smoother is taken to be a Crout ILU smoother with pivoting (\cite[Ch. 10.4.6]{saad2003iterative}).

These results indicate that although smoother-only solves are efficient for coarse meshes (mostly due to the low computational cost per Krylov iteration), their computational cost scales poorly to finer meshes. Preconditioning AMG results in mesh-independent iteration counts, and although the iteration count increases slightly with higher Péclet number, the solve time is consistently competitive with other methods. Comparing the exact and NGO-based two-level preconditioners, we see that the NGO-based approach results in slightly higher iteration counts, especially for advection-dominated problems. The reduced computational cost of NGOs does not materialise here, and the NGO-based preconditioners do not outperform their exact counterparts in terms of wall-time in this test case.

\subsubsection{Effect of training data}
\label{sec:advdiff-training-data}
In \cref{sec:training}, we described that the training procedure does not use a fixed dataset, but generates batches of training problems on the fly during training. In this section, we briefly study the effect that this choice has on the obtained results. To do this, we pre-generate a large number of PDE problems and train additional NGOs on subsets of this dataset. We use datasets of sizes \(100, 200, 400, \dots, 12800\) with an 80/20 test split to train models. To investigate the variability of the training procedure and the resulting NGO (i.e.~the effects of the random parameter initialisation and random selection of PDE problems), we train five copies of each model.

\begin{figure}
	\centering
	\begin{subfigure}{0.45\textwidth}
		\includegraphics[width=\textwidth]{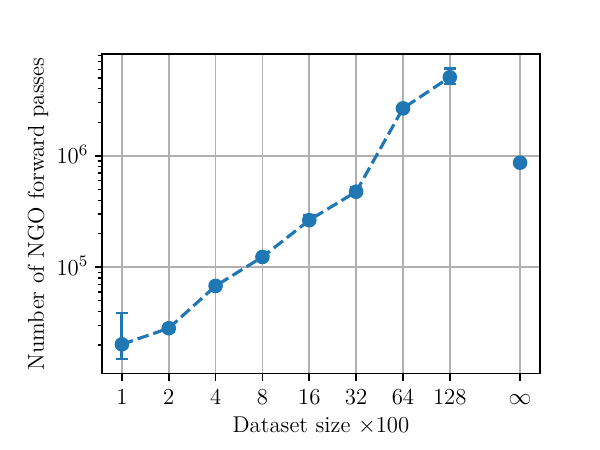}
		\caption{Training cost}
		\label{fig:advdiff2d-datasetsize-training-cost}
	\end{subfigure}
	\begin{subfigure}{0.45\textwidth}
		\includegraphics[width=\textwidth]{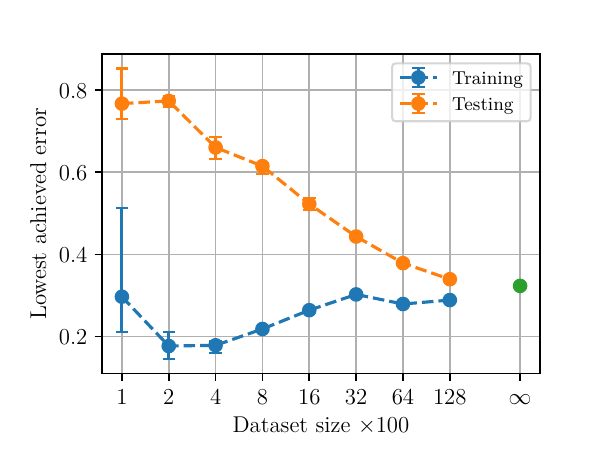}
		\caption{Training and testing loss}
		\label{fig:advdiff2d-datasetsize-training-loss}
	\end{subfigure}
	\caption{
		The effects of the dataset size on the training procedure of the NGO. Left: the number of forward passes of the NGO (i.e.~the training cost) as a function of dataset size. Right: the lowest achieved error on the training and testing datasets for various dataset sizes. In both plots, the \(\infty\) case corresponds to when the training is done without a fixed dataset, i.e.~according to \cref{alg:training}. The markers and error bars show the lowest, average, and highest values over the five models trained for each dataset.
	}
	\label{fig:advdiff2d-datasetsize-training}
\end{figure}

First, \cref{fig:advdiff2d-datasetsize-training} shows the computational cost of training as well as the errors of the resulting NGOs. \Cref{fig:advdiff2d-datasetsize-training-cost} shows that the computational cost increases as the size of the dataset is expanded. However, the dataset-free training has a lower computational cost than training on 6400 or 12800 samples, although it should be noted that the computational cost is also affected by the learning rate scheduling and stopping rule, which necessarily differ between the fixed-dataset and dataset-free training strategies. Therefore, the advantage in computational cost of the dataset-free training method may shrink if the schedulers and stopping criteria are optimised.

In \cref{fig:advdiff2d-datasetsize-training-loss}, the training and testing error are as expected: for very small datasets, the testing error is much higher than the training error, which is indicative of overfitting. As the dataset size increases, the training error increases and the testing error decreases. As the dataset size increases, both error metrics are expected to converge to the same value, which is then the \emph{expected} error of the model over the distribution of the data. For the dataset-free NGOs, for which there is no distinction between training error and testing error, the lowest achieved error lies between the training and testing errors of the other models. This indicates that the dataset-free training method indeed behaves as the limit of infinite training data. Importantly, the dataset-free training method does not appear to come at a cost of lower accuracy in the final model.

\begin{figure}
	\centering
	\includegraphics[width=0.45\textwidth]{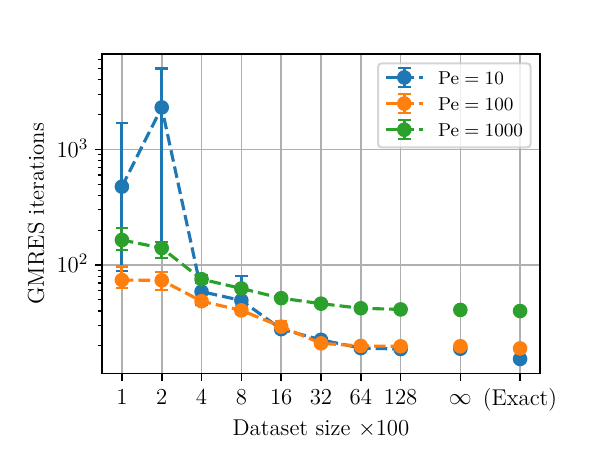}
	\caption{Average number of GMRES iterations for 10 random test problems discretised on \(128 \times 128\) biquadratic elements. The markers and error bars show the lowest, average, and highest values over the five models trained for each dataset.}
	\label{fig:advdiff2d-datasetsize-preconditioning}
\end{figure}

Second, \cref{fig:advdiff2d-datasetsize-preconditioning} shows the effectiveness of the resulting preconditioners. As expected, training on a larger dataset results in fewer GMRES iterations needed and therefore a better preconditioner, although there is a significant difference in behaviour between diffusion-dominated and advection-dominated problems. Again, models that are trained with \cref{alg:training} are of similar quality as those trained on large datasets, and show very consistent performance.

\subsubsection{3D results}
We now perform the same tests for advection-diffusion in three dimensions. The setup is kept the same as in the two-dimensional case: the distribution of Péclet numbers is exactly the same as in 2D, and the distribution of velocity fields is the direct 3D extension of the 2D case. This means that \(\boldsymbol\theta\) now has four channels instead of three. The smoother is again chosen to be a Crout ILU with pivoting.

The three-dimensional advection-diffusion case exposes a computational problem for the exact two-level preconditioner: the coarse matrix \(\mat{E}\) is now \(32768 \times 32768\), as it is in the 3D diffusion test case. However, unlike that test case, we can not make use of Kronecker products to assemble \(\mat{E}\), and instead have to assemble it as the triple matrix product \(\mat{E} = \mat{Z}\transpose\mat{A}\mat{Z}\). This step is found to be much slower than the other preconditioners tested, resulting in linear solves that are uncompetitive in terms of solve time. For this reason, the exact two-level preconditioners are omitted from this test case.

\begin{figure}
	\centering
	\includegraphics[width=0.45\textwidth]{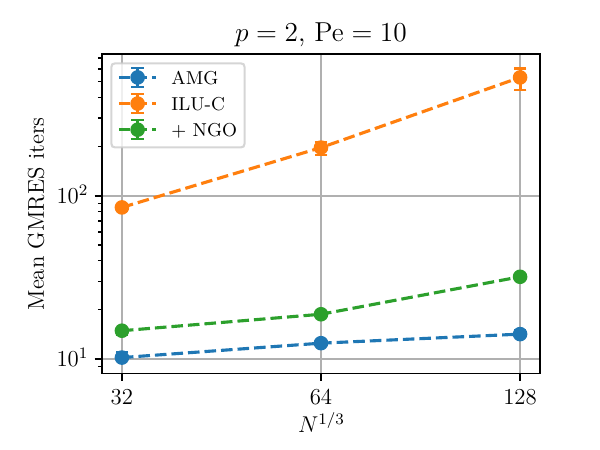}
	\includegraphics[width=0.45\textwidth]{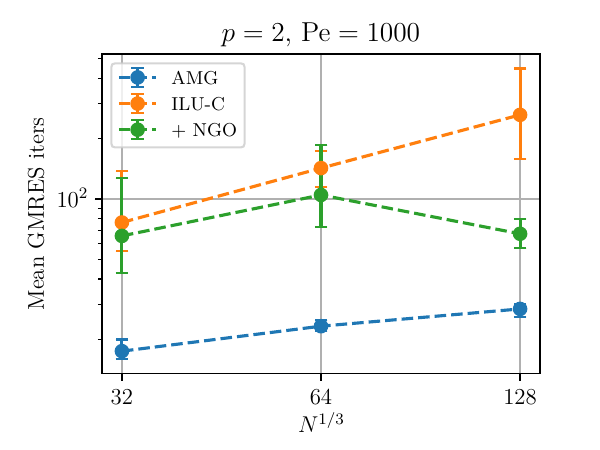} \\
	\includegraphics[width=0.45\textwidth]{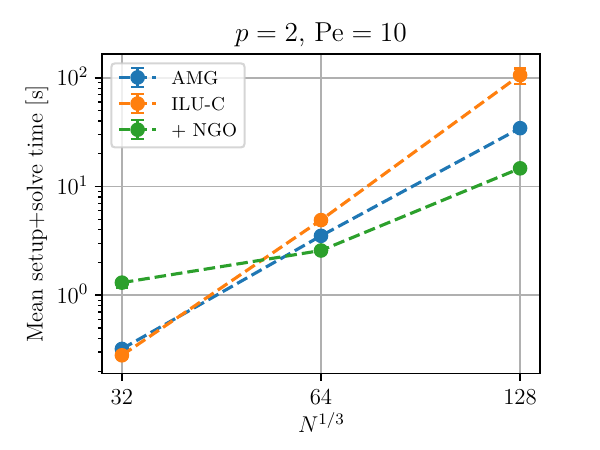}
	\includegraphics[width=0.45\textwidth]{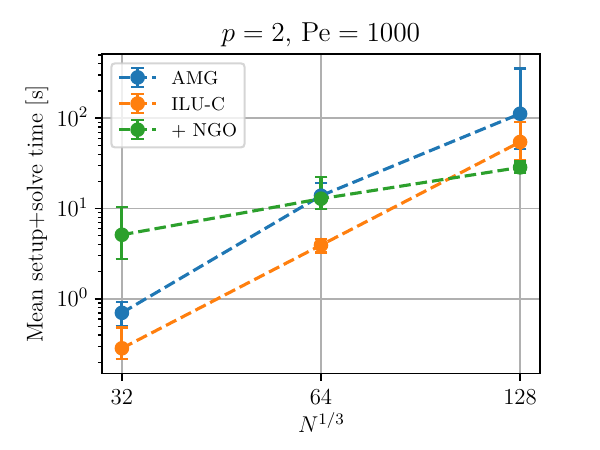}
	\caption{
		Number of GMRES iterations and total time to solution for various preconditioners, mesh sizes, and Péclet numbers. The markers and error bars represent the means, minima, and maxima over 10 random test problems.
	}
	\label{fig:advdiff3d-results}
\end{figure}

The results are in \cref{fig:advdiff3d-results}. This shows that the smoother-only preconditioner requires many iterations to converge, but is nonetheless relatively fast for coarse meshes due to the fast iterations. For finer meshes, AMG is faster. However, for the two finer meshes, the NGO coarse correction results in the fastest linear solves overall.

\section{Conclusions and outlook}
\label{sec:conclusion}
In this work, we construct NGO-based coarse corrections to accelerate the solution of discretised diffusion and advection-diffusion equations in two- and three-dimensional domains. The results are promising: compared to some reference methods, NGOs can result in significantly faster solves. Furthermore, the NGOs are trained in a way that does not require high-fidelity PDE solutions as training data.

However, the comparisons in solution time are performed using implementations that are not optimised for performance; the NGO coarse corrections, the exact coarse corrections, and the AMG baselines may all see significant speed-up from fine-tuning hyperparameters for performance.

The obtained results point to a number of directions for future research. One is the use of better training strategies: the difference between NGO-based and exact coarse corrections, although small, means that using NGO-based coarse corrections comes at a slight increase in GMRES or CG iteration count. Using a preconditioning-oriented training strategy such as that proposed by Dimola \etal\cite{dimola2025neural} may help decrease this gap. While such training methods may be computationally more expensive than the method proposed in this work, they can also be used to fine-tune a model that is first pre-trained using the methodology of this work, resulting in only a moderate increase in computational cost of training.

Another limitation of the current work is the type of problems that our NGO-based coarse corrections are applied to. While the linear systems we solve are now significantly larger than those in earlier work, they are still limited to simple scalar PDEs on Cartesian domains. Extending the proposed methodology to more complicated geometries is an important step in producing more broadly applicable preconditioners. Other reasonable extensions include vector-valued PDEs, such as those occurring in fluid dynamics (Stokes, Oseen) and solid mechanics (linear elasticity). Application to saddle-point problems (such as incompressible flows and incompressible elasticity) is a particular point of interest.

\FloatBarrier
\newpage
\printbibliography

\FloatBarrier
\newpage
\ifthesis
	\section{Supplementary material}
\else
	\appendix
\fi
\ifthesis
	\subsection{Tensorised FEM assembly}
	\label{app:tensorised-assembly}
\else
	\section{Tensorised FEM assembly}
	\label{app:tensorised-assembly}
\fi
To assemble \cref{eq:diffusion-weak-form} with a tensorised finite element basis (i.e.~quadrilaterals in 2D or hexahedra in 3D), we exploit the fact that all terms of the bilinear form can be written as a sum of Kronecker products. For simplicity, we show how this is done in 2D. First, write the 2D basis functions in their tensor product form:
\begin{align*}
	\varphi_{ij}(x, y) & = \varphi_i(x)\,\varphi_j(y).
\end{align*}
Then, the diffusion term \(\int_\Omega \nabla v \cdot \nabla u \, d\vec{x}\) can be written as follows:
\begin{align*}
	\int_\Omega \nabla \varphi_{ij}(x, y) \cdot \nabla \varphi_{kl}(x, y) \, d\vec{x}
	 & =
	\int_\Omega \pdx{}\varphi_{ij}(x, y) \, \pdx{}\varphi_{kl}(x, y) + \pdy{}\varphi_{ij}(x, y) \, \pdy{}\varphi_{kl}(x, y) \, d\vec{x}                           \\
	 & = \int_\Omega \varphi_i'(x) \, \varphi_j(y) \, \varphi_k'(x) \, \varphi_l(y) + \varphi_i(x) \, \varphi_j'(y) \, \varphi_k(x) \, \varphi_l'(y) \, d\vec{x}.
\end{align*}
Since the domain \(\Omega = (0, 1)^2\) is a Cartesian product, the integral over \(\Omega\) can be written as two nested integrals which can then be separated:
\begin{align*}
	 & \phantomeq \int_\Omega \nabla \varphi_{ij}(x, y) \cdot \nabla \varphi_{kl}(x, y) \, d\vec{x}                                                                                                  \\
	 & = \int_\Omega \varphi_i'(x) \, \varphi_j(y) \, \varphi_k'(x) \, \varphi_l(y) + \varphi_i(x) \, \varphi_j'(y) \, \varphi_k(x) \, \varphi_l'(y) \, d\vec{x}                                     \\
	 & = \int_0^1 \int_0^1 \varphi_i'(x) \, \varphi_j(y) \, \varphi_k'(x) \, \varphi_l(y) + \varphi_i(x) \, \varphi_j'(y) \, \varphi_k(x) \, \varphi_l'(y) \, dy \, dx                               \\
	 & = \int_0^1 \int_0^1 \varphi_i'(x) \, \varphi_j(y) \, \varphi_k'(x) \, \varphi_l(y) \, dy \, dx + \int_0^1 \int_0^1 \varphi_i(x) \, \varphi_j'(y) \, \varphi_k(x) \, \varphi_l'(y) \, dy \, dx \\
	 & = \int_0^1 \varphi_i'(x) \, \varphi_k'(x) \, \int_0^1 \varphi_j(y) \, \varphi_l(y) \, dy \, dx + \int_0^1 \varphi_i(x) \, \varphi_k(x) \, \int_0^1 \varphi_j'(y) \, \varphi_l'(y) \, dy \, dx \\
	 & = \int_0^1 \varphi_i'(x) \, \varphi_k'(x) \, dx\int_0^1 \varphi_j(y) \, \varphi_l(y) \, dy + \int_0^1 \varphi_i(x) \, \varphi_k(x) \, dx \int_0^1 \varphi_j'(y) \, \varphi_l'(y) \, dy.
\end{align*}
Therefore, if we define the matrices \(\mat{G}\) and \(\mat{K}\) as
\begin{align*}
	\mat{G}_{ij} = \int_0^1 \varphi_i(x) \, \varphi_j(x) \, dx, \quad 
	\mat{K}_{ij} = \int_0^1 \varphi_i'(x) \, \varphi_j'(x) \, dx,
\end{align*}
then we can write
\begin{align*}
	\int_\Omega \nabla \varphi_{ij}(x, y) \cdot \nabla \varphi_{kl}(x, y) \, d\vec{x}
	 & = \mat{K}_{ik} \, \mat{G}_{jl} + \mat{G}_{ik} \, \mat{K}_{jl}.
\end{align*}
Other terms of \cref{eq:diffusion-weak-form} can also be written as Kronecker products:
\begin{align*}
	\int_\Gamma \nabla \varphi_{ij} \cdot \vec{n} \, \varphi_{kl} \, d\vec{x}
	 &= \int_0^1          -    \pdx{\varphi_{ij}}(0, y) \, \varphi_{kl}(0, y) \, dy  && \text{(left boundary)}   \\
	 &+ \int_0^1 \phantom{-{}} \pdx{\varphi_{ij}}(1, y) \, \varphi_{kl}(1, y) \, dy  && \text{(right boundary)}  \\
	 &+ \int_0^1          -    \pdy{\varphi_{ij}}(x, 0) \, \varphi_{kl}(x, 0) \, dx  && \text{(bottom boundary)} \\
	 &+ \int_0^1 \phantom{-{}} \pdy{\varphi_{ij}}(y, 1) \, \varphi_{kl}(y, 1) \, dx, && \text{(top boundary)} \\
	\int_0^1          -    \pdx{\varphi_{ij}}(0, y) \, \varphi_{kl}(0, y) \, dy
	 &= \int_0^1 -\varphi_i'(0) \, \varphi_j(y) \, \varphi_k(0) \, \varphi_l(y) \, dy  \\
	 &= -\varphi_i'(0) \, \varphi_k(0) \, \int_0^1 \varphi_j(y) \, \varphi_l(y) \, dy, \\
	\int_0^1 \phantom{-{}} \pdx{\varphi_{ij}}(1, y) \, \varphi_{kl}(1, y) \, dy
	 &= \phantom{-{}}\varphi_i'(1) \, \varphi_k(1) \, \int_0^1 \varphi_j(y) \, \varphi_l(y) \, dy, \\
	\int_0^1          -    \pdy{\varphi_{ij}}(x, 0) \, \varphi_{kl}(x, 0) \, dx
	 &=          -   \varphi_j'(0) \, \varphi_l(0) \, \int_0^1 \varphi_i(x) \, \varphi_k(x) \, dx, \\
	\int_0^1 \phantom{-{}} \pdy{\varphi_{ij}}(x, 1) \, \varphi_{kl}(x, 1) \, dx
	 &= \phantom{-{}}\varphi_j'(1) \, \varphi_l(1) \, \int_0^1 \varphi_i(x) \, \varphi_k(x) \, dx.
\end{align*}

If we also define the 1-dimensional matrices
\begin{align*}
	\mat{F}_{ij}        & = \varphi_i'(1) \, \varphi_j(1) - \varphi_i'(0) \, \varphi_j(0), \\
	\mat{G}_{\Gamma,ij} & = \varphi_i(0) \, \varphi_j(0) + \varphi_i(1) \, \varphi_j(1),
\end{align*}
then, under suitable ordering of the 2D basis functions, we can compute the assembled bilinear form \(\mat{A}\) of \cref{eq:diffusion-weak-form} as:
\begin{multline}
	\mat{A} = \mat{K} \otimes \mat{G} + \mat{G} \otimes \mat{K} - \mat{F} \otimes \mat{G} - \mat{G} \otimes \mat{F}
	- \mat{F}\transpose \otimes \mat{G} - \mat{G} \otimes \mat{F}\transpose + \frac{C_s}{h}\left( \mat{G}_\Gamma \otimes \mat{G} + \mat{G} \otimes \mat{G}_\Gamma \right).
	\label{eq:diffusion-bilinear-form-kron}
\end{multline}
To formulate the coarse system \(\mat{E} = (\mat{Z}^{\text{(2D)}})\transpose \, \mat{A} \, \mat{Z}^{\text{(2D)}}\), we utilise the fact that \(\mat{Z}^{\text{(2D)}} = \mat{Z} \otimes \mat{Z}\) where \(\mat{Z}\) is the one-dimensional prolongation operator. This allows us to write:
\begin{align*}
	(\mat{Z}^{\text{(2D)}})\transpose \, \left( \mat{K} \otimes \mat{G} \right) \, \mat{Z}^{\text{(2D)}}
	 & = \left( \mat{Z} \otimes \mat{Z} \right)\transpose \, \left( \mat{K} \otimes \mat{G} \right) \, \left( \mat{Z} \otimes \mat{Z} \right) \\
	 & = \left( \mat{Z}\transpose \, \mat{K} \, \mat{Z} \right) \otimes \left( \mat{Z}\transpose \, \mat{G} \, \mat{Z} \right).
\end{align*}
By doing the same for all terms in \cref{eq:diffusion-bilinear-form-kron}, the coarse system can be assembled without using sparse matrix-matrix products of which the dimension equals the number of unknowns in the system.

Analogously, the discretisation of 3D diffusion has the tensorised form
\begin{align*}
	\mat{A}^{(\text{3D})}
	&= \mat{K} \oplus_3 \mat{G} - \mat{F} \oplus_3 \mat{G} - \mat{F}\transpose \oplus_3 \mat{G} + \frac{C_s}{h} \mat{G}_\Gamma \oplus_3 \mat{G}, \\
	\text{where } \mat{U} \oplus_3 \mat{V} &= \mat{U} \otimes \mat{V} \otimes \mat{V} + \mat{V} \otimes \mat{U} \otimes \mat{V} + \mat{V} \otimes \mat{V} \otimes \mat{U}.
\end{align*}
If the 3D basis is of the form \(\mat{Z}^{(\text{3D})} = \mat{Z} \otimes \mat{Z} \otimes \mat{Z}\), then assembly of the coarse system \((\mat{Z}^{(\text{3D})})\transpose\mat{A}^{(\text{3D})}\mat{Z}^{(\text{3D})}\) can again be done by computing each individual product, without ever forming \(\mat{A}^{(\text{3D})}\) itself.

\ifthesis
	\subsection{Model details}
\else
	\section{Model details}
\fi
\Cref{tab:params} shows the number of channels \(C\), as well as the total number of trainable parameters, for the different test problems.
\begin{table}
	\centering
	\caption{Number of channels and total parameter counts for the NGOs for different test problems.}
	\label{tab:params}
	\begin{tabular}{l r r}
		\toprule
		Test case & \(C\) & Params \\
		\midrule
		2D Diffusion           &  48 &  62256 \\
		3D Diffusion           &  48 & 108336 \\
		2D Advection-diffusion &  64 & 403137 \\
		3D Advection-diffusion &  64 & 730881 \\
		\bottomrule
	\end{tabular}
\end{table}

\ifthesis
	\subsection{Adjoint of a linear U-Net}
\else
	\section{Adjoint of a linear U-Net}
\fi
\label{sec:unet-adjoint}
The linear U-Net architecture of \cref{sec:linear-unet} defines a linear operator representing matrix-vector products with some matrix \(\mat{C}(\theta)\). In certain applications, it may be necessary to compute matrix-vector products with the adjoint of this matrix, i.e.~\(\mat{C}(\theta)\transpose\vec{v}\). For example, this may be the case when solving linear systems with the Bi-Conjugate Gradient method (BiCG), or when using goal-oriented adaptive mesh refinement (see Becker and Rannacher~\cite{becker2001optimal}) which requires solving the adjoint PDE.

The linear U-Net architecture is ``structurally symmetric'', in the sense that the transpose of a linear U-Net can be thought of as being another neural network with the same architecture, but different model parameters. Specifically, \cref{eq:linear-unet} can be transposed to yield:
\begin{subequations}
	\begin{align*}
		\mat{C}(\theta)\transpose\vec{f}
		 & = \lft\transpose \circ \unt_L\transpose \circ \prj\transpose(\vec{f}) \\
		\unt_l\transpose(\vec{x})
		 & = \cnv_l\transpose \circ \unt_{l-1}\transpose \circ \trcnv_l\transpose(\vec{x}) + \skp_l\transpose(\vec{x}) \\
		\unt_0\transpose(\vec{x})
		 & = \dense\transpose(\vec{x}) + \vec{x}.
	\end{align*}
\end{subequations}
The final dense layer simply multiplies the input vector \(\vec{x}\) by a matrix of trainable parameters, and therefore its adjoint is simply another dense layer with the transpose of that matrix. The other trainable layers, i.e.~\(\lft\), \(\prj\), \(\cnv_l\), and \(\trcnv_l\), are implemented as convolutions and transpose convolutions, which are the adjoint of one another. To be precise, a convolution \(\cnv_l\) is implemented in PyTorch as a \texttt{Conv2d}, and the adjoint \(\cnv_l\transpose\) is then given by a PyTorch \texttt{ConvTranspose2d} with the same \texttt{weight} parameter. For a parametrised linear U-Net, the pointwise multiplications \(\pw_l^{(\text{pre})}\) and \(\pw_l^{(\text{post})}\) must also be swapped in the adjoint.

The above means that the adjoint of a linear U-Net can be constructed programmatically, which is also done in this work. However, in many cases the adjoint does not need to be implemented separately at all: matrix-vector products with the adjoint are part of back-propagation during training, which a machine learning library usually performs automatically. Therefore, if a linear U-Net is implemented in some machine learning library that supports reverse-mode algorithmic differentiation (see Gebremedhin and Walther~\cite{gebremedhin2020introduction}), then matrix-vector products with the adjoint U-Net can be computed as a vector-Jacobian product.

\end{document}